\documentclass[11pt]{article}

\usepackage[margin=1in]{geometry}
\usepackage{amsmath,amssymb,mathtools,amsthm,bm}
\usepackage{graphicx,booktabs,array,tabularx}
\usepackage{enumitem}
\usepackage{xcolor,tikz,subcaption}
\usepackage{float,authblk}
\IfFileExists{algorithm.sty}
  {\usepackage{algorithm}}
  {\floatstyle{ruled}
   \newfloat{algorithm}{tbp}{loa}
   \floatname{algorithm}{Algorithm}}
\usepackage[hidelinks]{hyperref}
\usepackage[capitalize,nameinlink,noabbrev]{cleveref}

\graphicspath{{image/}{figures/}}
\numberwithin{equation}{section}

\newcommand{\E}{\mathbb{E}}

\newcommand{\R}{\mathbb{R}}
\newcommand{\M}{\mathcal{M}}
\newcommand{\F}{\mathrm{F}}
\newcommand{\T}{\mathsf{T}}
\newcommand{\op}{\mathrm{op}}

\newcommand{\cA}{\mathcal{A}}
\newcommand{\cB}{\mathcal{B}}
\newcommand{\cC}{\mathcal{C}}
\newcommand{\cG}{\mathcal{G}}
\newcommand{\cI}{\mathcal{I}}
\newcommand{\cL}{\mathcal{L}}
\newcommand{\cS}{\mathcal{S}}
\newcommand{\cU}{\mathcal{U}}
\newcommand{\cV}{\mathcal{V}}
\newcommand{\cX}{\mathcal{X}}
\newcommand{\cZ}{\mathcal{Z}}

\DeclareMathOperator*{\argmin}{argmin}

\DeclareMathOperator{\conv}{conv}

\DeclareMathOperator{\dom}{dom}

\DeclareMathOperator{\grad}{grad}

\DeclareMathOperator{\KKT}{KKT}

\DeclareMathOperator{\Ob}{Ob}

\DeclareMathOperator{\polar}{polar}
\DeclareMathOperator{\Proj}{Proj}
\DeclareMathOperator{\prox}{prox}

\DeclareMathOperator{\St}{St}
\DeclareMathOperator{\sym}{sym}
\DeclareMathOperator{\tr}{tr}

\newcommand{\norm}[1]{\lVert#1\rVert}
\newcommand{\abs}[1]{\lvert#1\rvert}
\newcommand{\ip}[2]{\langle#1,#2\rangle}

\theoremstyle{plain}
\newtheorem{theorem}{Theorem}[section]
\newtheorem{lemma}{Lemma}[section]
\newtheorem{proposition}{Proposition}[section]
\newtheorem{corollary}{Corollary}[section]
\newtheorem{assumption}{Assumption}[section]

\theoremstyle{remark}
\newtheorem{remark}{Remark}[section]

\crefname{assumption}{Assumption}{Assumptions}
\Crefname{assumption}{Assumption}{Assumptions}
\crefname{stepdisplacement}{Assumption}{Assumptions}
\Crefname{stepdisplacement}{Assumption}{Assumptions}
\crefname{algorithm}{Algorithm}{Algorithms}
\Crefname{algorithm}{Algorithm}{Algorithms}
\crefname{algstep}{step}{steps}
\Crefname{algstep}{Step}{Steps}
\crefformat{asspart}{#2(#1)#3}
\crefrangeformat{asspart}{#3(#1)#4--#5(#2)#6}

\crefname{theo}{Theorem}{Theorems}
\Crefname{theo}{Theorem}{Theorems}
\crefname{lemm}{Lemma}{Lemmas}
\Crefname{lemm}{Lemma}{Lemmas}
\crefname{prop}{Proposition}{Propositions}
\Crefname{prop}{Proposition}{Propositions}
\crefname{coro}{Corollary}{Corollaries}
\Crefname{coro}{Corollary}{Corollaries}
\crefname{assu}{Assumption}{Assumptions}
\Crefname{assu}{Assumption}{Assumptions}
\crefname{rema}{Remark}{Remarks}
\Crefname{rema}{Remark}{Remarks}

\newcommand{\whcomm}[2]{{\sffamily\color{purple}#1}{\sffamily\color{blue}#2}}

\providecommand{\svpcaFigureDir}{figures/}

\newcommand{\svpcaKKTPanel}[2]{%
  \begin{subfigure}[t]{0.478\linewidth}
    \centering
    \IfFileExists{\svpcaFigureDir#1.pdf}{%
      \includegraphics[width=\linewidth,height=58mm,keepaspectratio]{\svpcaFigureDir#1.pdf}%
    }{%
      \fbox{\parbox[c][56mm][c]{0.93\linewidth}{\centering
        \small\textsf{Figure reserved}\par\medskip
        \scriptsize\texttt{\detokenize{#1.pdf}}}}%
    }
    \caption{$(n,p)=#2$}
  \end{subfigure}%
}

\begin{document}

% \title{Convergence of Riemannian ADMM for Nonsmooth Optimization\\
% with Fixed and Adaptive Penalties}

\title{
A Single-Loop Riemannian ADMM with $O(\varepsilon^{-2})$ Iteration Complexity
%A Fixed-Penalty Riemannian ADMM for Nonsmooth Composite Optimization 
\whcomm{}{}

\footnotetext{Corresponding authors: Zhifeng Deng (\texttt{zhifengdeng@xmu.edu.cn}) and  Wen Huang (\texttt{wen.huang@xmu.edu.cn}). This work is partially supported by the National Natural Science Foundation of China (No. 12371311) and the Natural Science Foundation of Fujian Province (No. 2023J06004).  }
}

\author[1]{Wutao Si}
\author[2]{Zhifeng Deng}
\author[2]{Wen Huang}

\affil[1]{LISIC, Universit\'e du Littoral C\^{o}te d'Opale,
Calais, France.\vspace{.15cm}}
\affil[2]{School of Mathematical Sciences, Xiamen University, Xiamen, China.\vspace{.15cm}}

\date{}

\maketitle

\begin{abstract}
We consider the minimization of $f(x)+g(x)$ over a compact embedded manifold $\M$, where $f$ is smooth and $g$ is a convex Lipschitz regularizer that may be nonsmooth. %, as in sparse principal component analysis (PCA) with a row-sparsity penalty. 
The proposed Riemannian alternating direction method of multipliers (RADMM-F) finds an $\varepsilon$-approximate KKT point of the splitting formulation in $O(\varepsilon^{-2})$ iterations, using a single loop and a sufficiently large fixed penalty with a finite upper bound independent of $\varepsilon$. To the best of our knowledge, this is the first manifold ADMM to recover the Euclidean iteration bound for this nonsmooth splitting without inner iterations. This rate follows from the proposed normal compatibility condition on the manifold--regularizer pair $(\M,g)$, which controls the projection of differences between subgradients of $g$ onto the normal space at each $x\in\M$. The fixed-penalty descent estimate yields a computable test for adjusting the penalty without prior knowledge of its theoretical threshold. The resulting adaptive variant, RADMM-AdaF, increases the penalty only finitely many times. Under their respective assumptions, both methods attain asymptotic feasibility of the split variables, and every primal accumulation point is stationary. We verify compatibility for selected sparsity regularizers on Stiefel, oblique, tensor Stiefel, and product manifolds, including the row-wise $\ell_{2,1}$ penalty on the Stiefel manifold and its horizontal-slice analogue on the t-product tensor Stiefel manifold. In the tensor Principal Component Analysis (PCA) application, this penalty selects coordinate channels from hand and arm motion recordings used for gesture recognition. Numerical experiments demonstrate the effectiveness of the proposed
methods, with RADMM-AdaF outperforming state-of-the-art
methods in computational efficiency.
\end{abstract}

\section{Introduction}\label{sec:introduction}
We consider the composite optimization problem
\begin{equation}\label{eq:problem}
    \min_{x\in\M}F(x):=f(x)+g(x),
\end{equation}
where $\M$ is a nonempty compact embedded submanifold of a finite-dimensional Euclidean space $\E$, $f$ is smooth, and $g$ is convex and possibly nonsmooth. We assume that the Euclidean proximal mapping of $g$, denoted by
\begin{equation}\label{eq:proximal}
    \prox_{g/\rho}(z):=\argmin_{y\in\E}\left\{g(y)/\rho+\frac{1}{2}\norm{y-z}^2\right\},\qquad \forall z\in \E,\quad \forall \rho > 0,
\end{equation}
has a closed-form solution, such as $g = \|\cdot\|_1$ and $g=\|\cdot\|_{2, 1}$.
%can be evaluated efficiently. 
The manifold constraint describes requirements such as orthogonality or column normalization, while the convex regularizer $g$ typically promotes sparsity. Examples include sparse principal component analysis (PCA)~\cite{CZC10,XLY21}, feature selection~\cite{YSM11,TL12}, sparse oblique-manifold nonnegative matrix factorization~\cite{GMY21}, and sparse tensor PCA on the tensor Stiefel (t-Stiefel) manifold~\cite{MWY25}.
Imposing the manifold constraint directly in the proximal update can make the subproblem difficult even when the Euclidean proximal mapping of $g$ is inexpensive~\cite{CMSZ20,HW22}. This motivates the use of the alternating direction method of multipliers (ADMM), which preserves the Euclidean proximal update for~$g$.

Introducing a Euclidean copy $y$ of $x$ gives the ADMM splitting
\begin{equation}\label{eq:split}
    \begin{aligned}
        \min_{x,y}\quad&f(x)+g(y)\\\text{s.t.}\quad&x=y,\qquad x\in\M.
    \end{aligned}
\end{equation}
For suitable nonconvex Euclidean problems, proximal ADMM variants attain an $O(\varepsilon^{-2})$ iteration bound for KKT stationarity~\cite{JLMZ19}. Recovering this rate for nonsmooth manifold optimization with inexpensive updates remains a challenge. The manifold ADMM (MADMM) of Kovnatsky et al.~\cite{KGB16} updates $x$ by minimizing a smooth function over $\M$, a subproblem that generally requires inner iterations. Zhang et al.~\cite{ZMZ20}  %\update{establish an $O(\varepsilon^{-2})$ bound for multiblock problems with a smooth, unconstrained final Euclidean block, whereas in~\cref{eq:split}, the only unconstrained Euclidean block carries the nonsmooth term $g(y)$.}{}
propose a manifold ADMM scheme for multi-variables problems, which demands a Euclidean smooth subproblem in the split. For~\eqref{eq:problem}, the scheme in~\cite{ZMZ20} treats $f(x)$ as the unconstrained subproblem, making the desire split in~\eqref{eq:split} not applicable. %\update{Li et al.~\cite{LMS25} propose a Moreau-smoothed RADMM that introduces an auxiliary variable to approximate $g$ by its Moreau envelope. With the smoothing parameter, penalty, and stepsize chosen for the target accuracy, their method attains an $O(\varepsilon^{-4})$ bound.}{} 
More recently, Li et al.~\cite{LMS25} propose a Moreau-smoothed RADMM algorithm, which introduces an auxiliary Euclidean variable. Although the auxiliary variable can approximate $g$ by its Moreau envelope while retaining a Euclidean proximal update for $g$, the iteration complexity of the Moreau-smoothed RADMM is $O(\varepsilon^{-4})$. %\update{More recently,}{}
Under orthogonality constraints, Yuan's Moreau-smoothed ADMM~\cite{Yuan24} attains $O(\varepsilon^{-3})$ complexity, %\remove{ under orthogonality constraints}, 
while Deng et al.~\cite{DJHW26} obtain the same order on compact embedded manifolds without smoothing $g$. An alternative to ADMM is the manifold proximal gradient method (ManPG), which applies directly to~\eqref{eq:problem} and reaches its $\varepsilon$-stationarity criterion in $O(\varepsilon^{-2})$ outer iterations~\cite[Theorem~5.5 and Section~7]{CMSZ20}. This bound assumes that each search direction exactly minimizes a strongly convex proximal model over the current tangent space, which generally requires inner iterations. \Cref{tab:complexity} compares the iteration bounds and the work performed in each manifold update.

\begin{table}[H]
\caption{Outer iteration bounds and manifold updates for representative ADMM methods and ManPG.}\label{tab:complexity}
\centering\small\setlength{\tabcolsep}{2.2pt}\renewcommand{\arraystretch}{1.13}
\begingroup
\small
\setlength{\tabcolsep}{4pt}
\renewcommand{\arraystretch}{1.15}
\begin{tabular*}{\linewidth}{@{\extracolsep{\fill}}llcccc@{}}
\toprule
Method & Setting & Iterations & Finite penalty &  Single-loop\\
\midrule
ManPG~\cite{CMSZ20} & Stiefel~(Unsplit) & $O(\varepsilon^{-2})$ & --- &  No\\
\midrule
ADMM~\cite{JLMZ19} & Euclidean & $O(\varepsilon^{-2})$ & Yes & No\\
% \midrule
% prox-ADMM~\cite{ZMZ20} & Manifold & $O(\varepsilon^{-2})$ & Yes & Yes & No\\
% smooth-ADMM~\cite{ZMZ20} & Manifold & $O(\varepsilon^{-2})$ & Yes & No & Yes\\
\midrule
SOC~\cite{LO14} & Stiefel & ---& --- & Yes\\
MADMM~\cite{KGB16} & Manifold & --- & --- & No\\
RADMM~\cite{LMS25} & Compact & $O(\varepsilon^{-4})$ & No &  Yes\\
OADMM~\cite{Yuan24} & Stiefel & $O(\varepsilon^{-3})$ & No &  Yes\\
ARADMM~\cite{DJHW26} & Compact & $O(\varepsilon^{-3})$ & No &  Yes\\
\textbf{RADMM-F} (ours) & Compact & $\mathbf{O(\varepsilon^{-2})}$ & \textbf{Yes} & \textbf{Yes}\\
\bottomrule
\end{tabular*}
\endgroup
\par\smallskip\footnotesize\raggedright
\begin{itemize}[
  leftmargin=1em,
  % labelindent=2pt,
  % labelsep=0.5em,
  % labelwidth=*
]
    \item Setting: ``manifold'' denotes an embedded submanifold of a Euclidean space and ``compact'' denotes a compact embedded submanifold of a Euclidean space;
    \item Iterations: a dash under Iterations means the cited work gives no general bound;
    \item Finite penalty: indicate whether the penalty coefficient remains finite as $\varepsilon \to 0$. A dash under finite penalty means the cited work has no penalty term or gives no general bound;
\end{itemize}
% The nonsmooth $g$ column indicates whether the method permits a nonsmooth convex term in the objective. Both variants in~\cite[Algorithms~1 and~4]{ZMZ20} require a smooth, unconstrained final Euclidean block. The proximal variant permits nonsmooth terms in earlier blocks, whereas the retraction-based variant requires smoothness in every block. RADMM and OADMM use Moreau smoothing. A dash under Iterations means the cited work gives no general bound.\\ \textsuperscript{*}\zdcomm{Compact manifold subject to Assumptions~3.1--3.3?}.
\end{table}

We propose a single-loop fixed-penalty Riemannian ADMM (RADMM-F) for~\eqref{eq:split}. Each iteration combines a Euclidean proximal update for $g$ with one Riemannian gradient step for the $x$-subproblem followed by a retraction. Bounding the increase in the augmented Lagrangian requires control of the full multiplier increment in $\E$, whereas the manifold step controls only its tangent component. The proposed normal compatibility condition defined later in~\eqref{eq:normal} on $(\M,g)$ supplies the missing estimate by bounding the normal projection of differences between subgradients of $g$. Under \crefrange{ass:standing}{ass:displacement}, the resulting descent estimate holds for a sufficiently large penalty fixed independently of $\varepsilon$. RADMM-F therefore finds an $\varepsilon$-approximate KKT point of~\eqref{eq:split} in $O(\varepsilon^{-2})$ iterations, matching the order of the Euclidean bound.

Normal compatibility holds, for example, for row-wise $\ell_{2,1}$ regularization on the Stiefel manifold, for entrywise $\ell_1$ regularization on the oblique manifold, for horizontal-slice regularization on tensor Stiefel manifolds, and for regularization on compatible product manifolds. \Cref{tab:applicability} summarizes these pairs and retractions, and all listed retractions satisfy the retraction bound with $M_1=1<\sqrt{2}$. We also develop RADMM-AdaF, which uses a computable descent test to adaptively update the penalty without knowing its theoretical threshold. In RADMM-AdaF, the penalty increases only finitely many times, after which the convergence analysis applies with a constant penalty.

\begin{table}[t]
\caption{Manifold--regularizer pairs covered by the analysis and corresponding retractions. Product and tensor constructions are specified in \cref{sec:compatibility}.}\label{tab:applicability}
\centering\small\setlength{\tabcolsep}{4pt}\renewcommand{\arraystretch}{1.15}
\begin{tabularx}{\linewidth}{@{}>{\raggedright\arraybackslash}p{0.25\linewidth}>{\raggedright\arraybackslash}X>{\raggedright\arraybackslash}p{0.21\linewidth}@{}}\toprule
Manifold & Applicable regularizer $g$ & Retraction\\\midrule
Sphere $\St(n,1)$ & Entrywise $\ell_1$ & Normalization\\
Stiefel $\St(n,p)$ & Row-wise $\ell_{2,1}$ & Polar\\
Oblique & Entrywise $\ell_1$; row-wise $\ell_{2,1}$ & Normalization\\
t-product Stiefel & Horizontal-slice group norm & t-polar\\
Products of the above & Separable sums; norms on compatible blocks & Product retraction\\\bottomrule
\end{tabularx}
% \par\smallskip\footnotesize\raggedright
% Entrywise $\ell_1$ on $\St(n,p)$ with $n\geq p\geq2$ fails normal compatibility; see Proposition~\ref{prop:l1-limit}.
\end{table}

\subsection{Related work}\label{sec:related}

Splitting methods are well suited to~\eqref{eq:problem} because introducing a Euclidean copy $y$ of $x$ allows the $x$-update to enforce the manifold constraint and the $y$-update to use the inexpensive proximal mapping of the nonsmooth term $g$. Early manifold applications included SOC for orthogonality constraints~\cite{LO14} and MADMM for nonsmooth problems in computer vision, including nonrigid shape correspondence~\cite{KGB16}. In parallel, convergence analyses of multiblock ADMM covered proximal variants for nonconvex Euclidean problems~\cite{JLMZ19} and proximal and retraction-based variants for problems with manifold-constrained blocks~\cite{ZMZ20}. Inexact and semismooth Newton augmented Lagrangian methods also addressed nonsmooth optimization on embedded manifolds~\cite{DP23,ZBDZ23}. More recent manifold ADMM schemes with inexpensive updates include RADMM for applications such as sparse PCA~\cite{LMS25}, OADMM for nonsmooth composite objectives under orthogonality constraints~\cite{Yuan24}, and ARADMM for nonsmooth regularization on compact embedded manifolds~\cite{DJHW26}. %In the Euclidean multiblock setting, Deng et al.~\cite{DSH26} developed a convergence analysis for proximal ADMM that exploits the block anti-upper triangular structure of the constraints.

In Euclidean ADMM, a smooth block can provide control of the multiplier increments. Jiang et al.~\cite{JLMZ19} use a smooth final block to obtain an $\varepsilon$-KKT point in $O(\varepsilon^{-2})$ iterations for nonconvex multiblock problems. For block anti-upper triangular constraints, Deng et al.~\cite{DSH26} obtain multiplier control one block row at a time, allowing nonsmooth blocks alongside suitably placed smooth blocks.

The $O(\varepsilon^{-2})$ bound %\update{extends}{}
does not extend to manifold ADMM %\update{under a restriction on the final block}{}
in general. Zhang et al.~\cite{ZMZ20} require a smooth, unconstrained Euclidean subproblem whose optimality condition controls the full multiplier increment, which is not applicable for the split~\eqref{eq:split}. %\remove{Their proximal ADMM permits nonsmooth terms in the earlier blocks, but each manifold update requires solving a subproblem, which generally needs inner iterations. Their retraction-based variant uses gradient steps with line search and requires smooth objectives in all blocks. Neither bound applies directly to~\cref{eq:split}, where the only unconstrained Euclidean block carries the nonsmooth $g(y)$.} 
The RADMM of Li et al.~\cite{LMS25} replaces the subproblem on manifold in MADMM~\cite{KGB16} with a single Riemannian gradient step, and introduces an auxiliary variable of a unconstrained Moreau-smoothed subproblem. %\update{Reducing the smoothing error increases the Lipschitz constant of the surrogate gradient, and the resulting choices of penalty and stepsize yield}{}
For the split~\eqref{eq:split}, the Moreau-smoothed RADMM, however, yields a bound $O(\varepsilon^{-4})$. Under orthogonality constraints, Yuan's OADMM~\cite{Yuan24} combines Moreau smoothing technique with proximal linearization and attains $O(\varepsilon^{-3})$ complexity. On compact embedded manifolds, the ARADMM of Deng et al.~\cite{DJHW26} attains the same $O(\varepsilon^{-3})$ bound without smoothing $g$. ARADMM increases the penalty as $k^{1/3}$ and dampens the multiplier update according to the primal residual. Both features persist when $\M=\E$ is substituted formally, so the iteration differs from that of the classical fixed-penalty Euclidean ADMM.

Riemannian proximal methods are a well-established approach to solving~\eqref{eq:problem} directly in the variable $x\in\M$. First-order methods include ManPG and ManPG-Ada~\cite{CMSZ20}, RPG~\cite{HW22}, and its inexact variant IRPG~\cite{HW23}. Accelerated variants of the first-order methods include AManPG~\cite{HW22a}, V-ARPG and P-ARPG~\cite{HW22}, and RAPG~\cite{FJHY25}. Higher-order methods incorporate curvature information through proximal quasi-Newton or Newton-type updates~\cite{WY23,WY24,SAH24,HS24}. Among the first-order methods, ManPG, RPG, and IRPG attain the same $O(\varepsilon^{-2})$ outer iteration order as RADMM-F under their respective stationarity criteria. RPG attains an $O(1/k)$ objective-gap bound under retraction convexity of both $f$ and $g$~\cite{HW22}. The IRPG framework~\cite{HW23} subsumes the exact RPG~\cite{HW22} and also covers ManPG~\cite{CMSZ20} with a sufficiently accurate but not exact solution of the tangent proximal subproblem. %\update{accurate tangent solve}{}. 

% \zdcomm{The discussion of ManPG being a representative is now in the numerical section.}

%RPG evaluates $g(R_x(\eta))$, which can be nonconvex in the tangent direction $\eta$ even when $g$ is convex in the ambient space. ManPG uses $g(x+\eta)$, yielding a strongly convex tangent-space subproblem for the Euclidean regularizers considered here. A sufficiently accurate ManPG direction also qualifies as an inexact RPG step under the conditions of~\cite{HW23}. We therefore use ManPG as the representative first-order proximal method in the numerical comparison.

\subsection{Contributions}\label{sec:contributions}
The contributions of this paper are summarized as follows.
\begin{enumerate}
\item \textbf{Normal compatibility.} We identify a condition~\eqref{eq:normal} on the manifold--regularizer pair that provides the normal component estimate needed to control multiplier increments. \Cref{tab:applicability} lists the pairs for which we verify this condition.
\item \textbf{A single-loop $O(\varepsilon^{-2})$ Riemannian ADMM.} We establish asymptotic feasibility, convergence of the objective values, stationarity of every primal accumulation point, and an $O(\varepsilon^{-2})$ iteration bound for $\varepsilon$-approximate KKT points of~\eqref{eq:split}. The sufficiently large penalty is independent of the target accuracy.
\item \textbf{An adaptive penalty strategy.} A computable descent test yields a method that increases the penalty only finitely many times and retains the asymptotic convergence guarantees.
\end{enumerate}
\subsection{Organization}
\cref{sec:preliminaries} introduces the notation and preliminaries.~\cref{sec:fixed} presents RADMM-F and its convergence and complexity analysis.~\cref{sec:adaptive} develops the adaptive penalty strategy.~\cref{sec:compatibility} verifies normal compatibility for the listed manifold--regularizer pairs. ~\cref{sec:experiments} reports numerical experiments, and~\cref{sec:conclusion} concludes the paper.

\section{Notation and Preliminaries}\label{sec:preliminaries}

We work in a finite-dimensional Euclidean space $\E$. Lower-case letters (e.g., $x$ and $y$) denote generic variables, which may
represent vectors, matrices, or tensors depending on the context.
When a distinction is needed, we use upper-case letters (e.g., $A$)
for matrices, and calligraphic letters
(e.g., $\mathcal{A}$) for tensors.
Dimensions are determined by the context.
We write $\ip{\cdot}{\cdot}$ for the Euclidean inner product and $\norm{\cdot}$ for its associated norm. For matrix variables, these are the Frobenius inner product and norm, that is $\ip{X}{Y}=\tr(X^\T Y)$, $\norm{X}=\norm{X}_{\F}$. For a linear map $A$ between Euclidean spaces, $\norm{A}_{\op}$ denotes its induced operator norm. For a square matrix $S$, we define $\sym(S):=(S+S^\T)/2$. For a set $C\subseteq\E$, $\conv C$ denotes its convex hull. For $a=[a_1,\ldots,a_n]^{\T}\in\mathbb{R}^n$,
$\operatorname{Diag}(a)\in\mathbb{R}^{n\times n}$ denotes the diagonal
matrix with diagonal entries $a_1,\ldots,a_n$.
For $A\in\mathbb{R}^{n\times n}$,
$\operatorname{diag}(A)=[A_{11},\ldots,A_{nn}]^{\T}\in\mathbb{R}^n$
denotes the vector of its diagonal entries. The symbol $\odot$ denotes the Hadamard (entrywise) product:
for matrices $A$ and $B$ of the same size,
$(A\odot B)_{ij}=A_{ij}B_{ij}$.
For $X\in\R^{n\times p}$, let $X_{i:}$ denote its $i$th row. The row-wise $\ell_{2,1}$ norm and the entrywise $\ell_1$ norm are defined by $\norm{X}_{2,1}:=\sum_{i=1}^n\norm{X_{i:}}_2$ and $\norm{X}_1:=\sum_{i=1}^n\sum_{j=1}^p\abs{X_{ij}}$. These norms coincide when $p=1$ and provide examples of convex Lipschitz regularizers considered in this paper.

Let $h:\E\to\R\cup\{+\infty\}$ be a proper closed convex function, with domain $\dom h:=\{x\in\E:h(x)<+\infty\}$. Its convex subdifferential at $x\in\dom h$ is $\partial h(x):=\{\xi\in\E:h(y)\geq h(x)+\ip{\xi}{y-x}\text{ for all }y\in\E\}$, and $\partial h(x):=\varnothing$ for $x\notin\dom h$. In particular, the subdifferential of the Euclidean norm is given by
\begin{equation}\label{eq:norm-subdiff}\partial\norm{a}_2=\begin{cases}\left\{\dfrac{a}{\norm{a}_2}\right\},&a\neq0,\\\{\xi\in\R^p:\norm{\xi}_2\leq1\},&a=0.\end{cases}\end{equation}
If $g:\E\to\R$ is convex and Lipschitz continuous with constant $\ell_g$, then $\norm{s}\leq\ell_g$ for all $x\in\E$ and $s\in\partial g(x)$. For the proper closed convex function $h$ above, the proximal mapping is defined by
\begin{equation*}
    \prox_{th}(z):=\argmin_{y\in\E}\{th(y)+\tfrac12\norm{y-z}^2\},\qquad z\in\E,\quad t>0.
\end{equation*}
The minimizer exists and is unique, and $u=\prox_{th}(z)$ if and only if $(z-u)/t\in\partial h(u)$.

We recall the geometric notions used below and refer to~\cite{AMS08,Bou23} for further background. Let $\M$ be a smooth embedded submanifold of $\E$, equipped with the metric induced by the ambient Euclidean inner product. For $x\in\M$, let $\T_x\M$ and $\mathrm{N}_x\M=(\T_x\M)^\perp$ denote its tangent and normal spaces, respectively. The corresponding orthogonal projections are
\[P_x:=\Proj_{\T_x\M},\qquad Q_x:=\Proj_{\mathrm{N}_x\M}=I-P_x,\]
where $I$ is the identity operator on $\E$. If $f$ is differentiable on an open neighborhood of $\M$, its Riemannian gradient is $\grad f(x)=P_x\nabla f(x)$, where $\nabla f(x)$ denotes the ambient Euclidean gradient. The tangent bundle of $\M$ is $\T\M:=\{(x,v):x\in\M,v\in \T_x\M\}$. Throughout the paper, we assume that the retraction $R:\T\M\to\M$ is smooth and defined on the whole tangent bundle. Writing $R_x(v):=R(x,v)$, the defining properties of a retraction are $R_x(0)=x$, $\mathrm DR_x(0)[v]=v$ for every $x\in\M$ and $v\in \T_x\M$, where $\mathrm DR_x(0)$ is the derivative of $R_x$ with respect to its tangent argument at the origin.

A point $x^*\in\M$ is called a first-order stationary point of~\eqref{eq:problem} if there exists $s^*\in\partial g(x^*)$ such that $P_{x^*}(\nabla f(x^*)+s^*)=0$. The first-order KKT conditions for the splitting formulation~\eqref{eq:split} are
\begin{equation}\label{eq:kkt}\begin{aligned}0&=P_{x^*}(\nabla f(x^*)+\lambda^*),\\0&\in\partial g(y^*)-\lambda^*,\\0&=x^*-y^*,\qquad x^*\in\M.\end{aligned}\end{equation}
Thus, $x^*$ is a first-order stationary point of~\eqref{eq:problem} if and only if there exists $\lambda^*$ such that $(x^*,x^*,\lambda^*)$ satisfies~\eqref{eq:kkt}.

For $x\in\M$, define
\begin{equation}\label{eq:kkt-residual}\mathcal R(x,y,\lambda)^2:=\norm{P_x(\nabla f(x)+\lambda)}^2+\operatorname{dist}(\lambda,\partial g(y))^2+\norm{x-y}^2.\end{equation}
A triple is called an $\varepsilon$-approximate KKT point if $\mathcal R(x,y,\lambda)\leq\varepsilon$. This criterion measures stationarity and feasibility of~\eqref{eq:split} at the split variables.

\section{A Riemannian ADMM with Fixed Penalty}\label{sec:fixed}
\subsection{Algorithm description}
The augmented Lagrangian associated with~\eqref{eq:split} is
\begin{equation}\label{eq:lagrangian}\cL_\rho(x,y,\lambda):=f(x)+g(y)+\ip{\lambda}{x-y}+\frac\rho2\norm{x-y}^2,\end{equation}
where $\lambda\in\E$ is the Lagrange multiplier and $\rho>0$ is the penalty parameter. We propose a Riemannian ADMM that keeps $\rho$ fixed throughout the iterations. The method, denoted by RADMM-F, is summarized in \cref{alg:fixed}.
\begin{algorithm}[t]
\caption{Riemannian ADMM with a fixed penalty (RADMM-F)}\label{alg:fixed}
\textbf{Input:} $x^0\in\M$, $y^0,\lambda^0\in\E$, and a fixed penalty parameter $\rho>0$.\\
\textbf{For} $k=0,1,\ldots$:
\begin{enumerate}
\item\label[algstep]{step:fixed-proximal} Update $y^{k+1}=\argmin_{y\in\E}\cL_\rho(x^k,y,\lambda^k)=\prox_{g/\rho}(x^k+\lambda^k/\rho)$.
\item\label[algstep]{step:fixed-tangent} Compute the tangent direction
\[\begin{aligned}v^k&=-\frac1\rho\grad_x\cL_\rho(x^k,y^{k+1},\lambda^k)\\&=-\frac1\rho\bigl[\grad f(x^k)+P_{x^k}(\lambda^k+\rho(x^k-y^{k+1}))\bigr],\end{aligned}\]
and set $x^{k+1}=R_{x^k}(v^k)$.
\item\label[algstep]{step:fixed-multiplier} Update $\lambda^{k+1}=\lambda^k+\rho(x^k+v^k-y^{k+1})$.
\end{enumerate}
\end{algorithm}
Each iteration handles the nonsmooth regularizer through an exact Euclidean proximal update and the manifold constraint through a single Riemannian gradient step with stepsize $1/\rho$, followed by a retraction. The multiplier update uses the tangent-space predictor $x^k+v^k$, whereas the primal iterate is given by the retracted point $x^{k+1}=R_{x^k}(v^k)$. 

\subsection{Convergence analysis}

We state the convergence theorem first and prove it in three steps. We first bound the iterates and use normal compatibility to control the multiplier increments. We then establish sufficient decrease of a potential function. Summing this estimate gives stationarity of the accumulation points and an $O(\varepsilon^{-2})$ iteration bound for the splitting KKT residual.

\subsubsection{Assumptions and main result}

\begin{assumption}\label{ass:standing}The following conditions hold:
\begin{enumerate}\renewcommand{\theenumi}{\roman{enumi}}\renewcommand{\labelenumi}{(\theenumi)}
\item\label[asspart]{part:manifold} $\M$ is a nonempty compact smooth embedded submanifold of $\E$, and $R:\T\M\to\M$ is a smooth retraction defined on the whole tangent bundle.
\item\label[asspart]{part:objective} $f:\E\to\R$ is continuously differentiable, and its gradient is Lipschitz continuous on $\conv\M$: there exists $L_\nabla\geq0$ such that $\norm{\nabla f(x)-\nabla f(y)}\leq L_\nabla\norm{x-y}$, for all $x,y\in\conv\M$.
\item\label[asspart]{part:regularizer} $g:\E\to\R$ is convex and globally Lipschitz continuous with constant $\ell_g\geq0$.
\end{enumerate}
\end{assumption}

For the retraction $R$ in \cref{ass:standing}\cref{part:manifold} and the objective $f$ in \cref{ass:standing}\cref{part:objective}, we recall the following estimates from the analysis of Riemannian gradient descent~\cite[Lemma~2.7 and Appendix~B, (B.3)--(B.4)]{BAC19}.

\begin{lemma}\label{lem:retraction-pullback}
Under \cref{ass:standing}\cref{part:manifold}, there exist constants $M_1,M_2>0$, depending only on $\M$ and $R$, such that, for all $x\in\M$ and $\eta\in \T_x\M$,
\begin{align}
\norm{R_x(\eta)-x} &\leq M_1\norm{\eta},\label{eq:retraction-lip}\\
\norm{R_x(\eta)-x-\eta} &\leq M_2\norm{\eta}^2.\label{eq:retraction-remainder}
\end{align}
Under \cref{ass:standing}\crefrange{part:manifold}{part:objective}, there exists $L_\Delta>0$ such that, for all $x\in\M$ and $\eta\in \T_x\M$,
\begin{equation}
  \abs{f(R_x(\eta))-f(x)-\ip{\grad f(x)}{\eta}}\leq\frac{L_\Delta}{2}\norm{\eta}^2.\label{eq:pullback}
\end{equation}
\end{lemma}

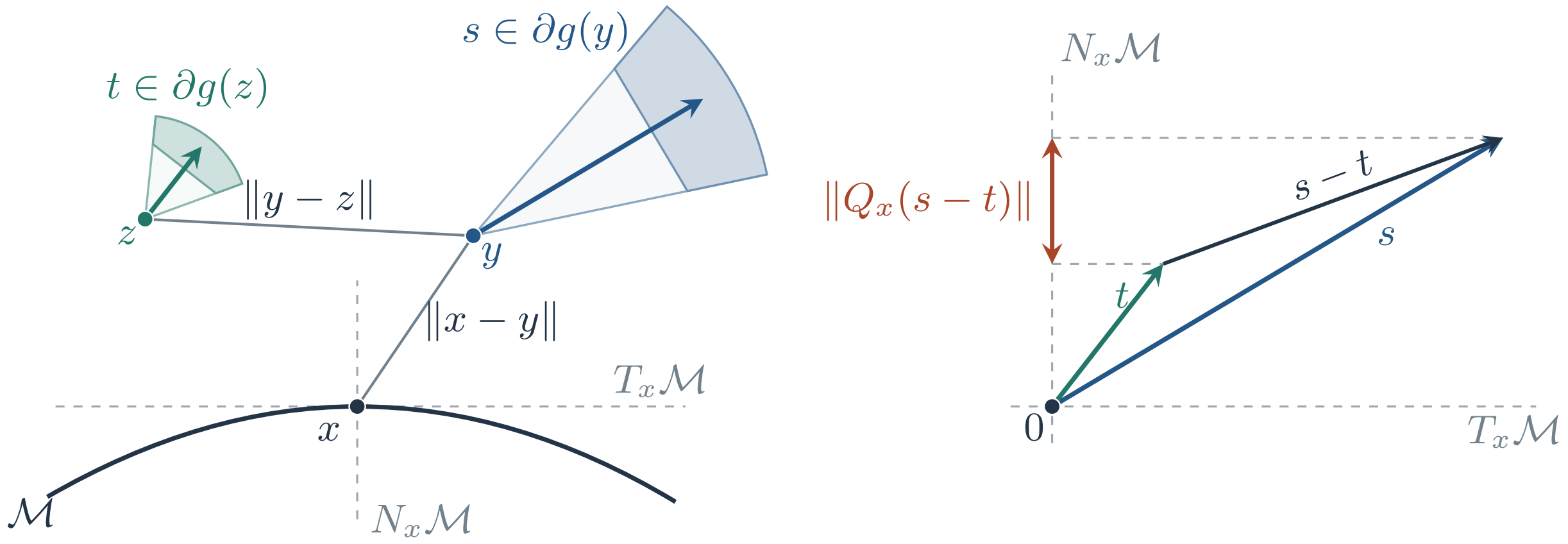
\begin{figure}[H]
\centering
\begingroup
\definecolor{ncInk}{HTML}{243447}
\definecolor{ncAxis}{HTML}{72818B}
\definecolor{ncBlue}{HTML}{245787}
\definecolor{ncTeal}{HTML}{227769}
\definecolor{ncClay}{HTML}{A94528}
\resizebox{0.98\linewidth}{!}{%
\begin{tikzpicture}[x=1.30cm,y=1.30cm,font=\footnotesize,>=stealth,
  guide/.style={draw=ncAxis!70,dash pattern=on 2pt off 2pt,line width=.45pt},
  vector/.style={->,line width=1.05pt,line cap=round},
  point/.style={circle,fill=#1,draw=white,line width=.35pt,inner sep=0pt,minimum size=3.6pt},
  every node/.style={inner sep=1.5pt}]

% Left panel: base points, subgradients, and displacements.
\coordinate (x) at (0,0);
\coordinate (y) at (.70,1.03);
\coordinate (z) at (-1.28,1.13);
\draw[guide] (-1.82,0)--(1.98,0);
\draw[guide] (0,-.68)--(0,.76);
\draw[ncInk,line width=1pt] (-1.87,-.545) .. controls (-1.24,-.181) and (-.62,0) .. (x) .. controls (.64,0) and (1.28,-.189) .. (1.92,-.575);
\node[ncInk,below left] at (-1.77,-.51) {$\M$};
\node[ncAxis,above] at (1.83,.01) {$T_x\M$};
\node[ncAxis,right] at (.03,-.69) {$N_x\M$};
\draw[ncAxis,line width=.6pt] (z)--(y)--(x);
\path (z)--(y) node[midway,above,ncInk] {$\norm{y-z}$};
\path (x)--(y) node[midway,right,ncInk] {$\norm{x-y}$};

\begin{scope}[shift={(y)},rotate=30.78]
  \fill[ncBlue!4] (0,0)--(-19:1.81) arc (-19:19:1.81)--cycle;
  \draw[ncBlue!52,line width=.48pt] (-19:1.81)--(0,0)--(19:1.81);
  \filldraw[fill=ncBlue!22,draw=ncBlue!65,line width=.48pt] (-19:1.32)--(-19:1.81) arc (-19:19:1.81)--(19:1.32)--cycle;
  \draw[vector,ncBlue] (0,0)--(1.615,0);
\end{scope}
\begin{scope}[shift={(z)},rotate=52.08]
  \fill[ncTeal!4] (0,0)--(-32:.624) arc (-32:32:.624)--cycle;
  \draw[ncTeal!52,line width=.48pt] (-32:.624)--(0,0)--(32:.624);
  \filldraw[fill=ncTeal!22,draw=ncTeal!65,line width=.48pt] (-32:.455)--(-32:.624) arc (-32:32:.624)--(32:.455)--cycle;
  \draw[vector,ncTeal] (0,0)--(.556,0);
\end{scope}

\node[point=ncInk] at (x) {};
\node[point=ncBlue] at (y) {};
\node[point=ncTeal] at (z) {};
\node[ncInk,below left=2pt] at (x) {$x$};
\node[ncBlue,below right] at (y) {$y$};
\node[ncTeal,below left] at (z) {$z$};
\node[ncBlue] at (1.14,2.26) {$s\in\partial g(y)$};
\node[ncTeal] at (-1.02,1.92) {$t\in\partial g(z)$};

% Right panel: the two vectors at a common origin.
\begin{scope}[xshift=5.45cm]
  \coordinate (o) at (0,0);
  \coordinate (s) at (2.72,1.62);
  \coordinate (t) at (.67,.86);
  \draw[guide] (-.25,0)--(2.92,0);
  \draw[guide] (0,-.22)--(0,2.03);
  \draw[guide] (0,.86)--(t);
  \draw[guide] (0,1.62)--(s);
  \node[ncAxis,above right] at (0,2.01) {$N_x\M$};
  \node[ncAxis,below] at (2.79,-.01) {$T_x\M$};
  \draw[vector,ncBlue] (o)--(s) node[pos=.70,below right] {$s$};
  \draw[vector,ncTeal] (o)--(t) node[pos=.78,left] {$t$};
  \draw[->,ncInk,line width=.85pt] (t)--(s) node[pos=.52,above,sloped] {$s-t$};
  \draw[<->,ncClay,line width=1pt] (0,.86)--(0,1.62) node[midway,left=2pt] {$\norm{Q_x(s-t)}$};
  \node[point=ncInk] at (o) {};
  \node[ncInk,below left] at (o) {$0$};
\end{scope}
\end{tikzpicture}}
\endgroup
\caption{Illustration of normal compatibility at $x\in\M$. The shaded caps on the left indicate possible subgradient tips at $y$ and $z$. On the right, $s$ and $t$ are drawn from a common origin on an enlarged scale.}
\label{fig:normal-compatibility}
\end{figure}

\Cref{ass:normal} compares subgradients of $g$ at any two points $y,z\in\E$, which may lie outside $\M$. For each $x\in\M$, it bounds the projection of their difference onto $\mathrm{N}_x\M$, as illustrated in \cref{fig:normal-compatibility}.

\begin{assumption}[Normal compatibility]\label{ass:normal}
There exist $L_N,\kappa_N\geq0$ such that
\begin{equation}\norm{Q_x(s-t)}\leq L_N\norm{y-z}+\kappa_N\norm{x-y}\,\norm{s-t}\label{eq:normal}\end{equation}
for every $x\in\M$, $y,z\in\E$, $s\in\partial g(y)$, and $t\in\partial g(z)$. The constants $L_N$ and $\kappa_N$ are independent of the parameters in \cref{alg:fixed}.
\end{assumption}

Normal compatibility controls the multiplier increment. To establish sufficient decrease of the potential function, we also need to control the penalty term arising from the displacement of the retracted iterate. \Cref{ass:displacement} bounds the retraction displacement so that the decrease from the tangent step dominates this term.

% \remove{\textbf{Assumption 3.3 (Iterate displacement).} For the iterates generated by \cref{alg:fixed} with a fixed penalty $\rho>0$, there exists $0<m<\sqrt{2}$ such that $\norm{x^{k+1}-x^k}\leq m\norm{v^k}$ for every $k\geq2$.}

% \remove{A convenient sufficient condition for Assumption~3.3 can be checked directly for the chosen retraction $R$ in \cref{ass:standing}\cref{part:manifold}.}

\begin{assumption}[Retraction displacement]\label{ass:displacement}
The chosen globally smooth retraction $R$ satisfies~\eqref{eq:retraction-lip} with a constant $0<M_1<\sqrt{2}$.
\end{assumption}

Several common retractions satisfy~\cref{ass:displacement}. For example, the polar retraction on the Stiefel manifold and column normalization on the oblique manifold both satisfy~\eqref{eq:retraction-lip} with $M_1=1$.

% \zdcomm{The penalty threshold is moved from \cref{lem:descent} to the statement of the main result.}

Set $\ell_f:=\max_{x\in\M}\norm{\nabla f(x)}$, $L_f:=\max\{L_\nabla,L_\Delta\}$, $A_0:=L_f/2+M_2(3\ell_g+2\ell_f)$, and $\rho_0:=2\kappa_N(\ell_f+2\ell_g)$, where $M_2$ and $L_\Delta$ are given by \cref{lem:retraction-pullback}. Let $C_\lambda$ be the constant in \cref{lem:dual-increment}. For $c_1\in(0,1)$, consider the penalty condition
\begin{equation}
\rho\geq\bar\rho:=\max\left\{\rho_0,\sqrt{\frac{8C_\lambda}{c_1}},\frac{A_0+\sqrt{A_0^2+4c_1C_\lambda}}{c_1}\right\}.\label{eq:threshold}
\end{equation}
\cref{thm:fixed} gives the main global convergence result of~\cref{alg:fixed}.
\begin{theorem}\label{thm:fixed}
Fix $\rho>0$ in \cref{alg:fixed} and suppose \crefrange{ass:standing}{ass:displacement} hold. If $\rho$ satisfies~\eqref{eq:threshold} with $c_1:=1-M_1^2/2$, then the tangent steps $v^k$ and the increments of $x^k$, $y^k$, and $\lambda^k$ are square summable. Moreover, $x^k-y^k\to0$, and every accumulation point $(x^*,y^*,\lambda^*)$ satisfies
\[
x^*=y^*\in\M,\qquad \lambda^*\in\partial g(y^*),\qquad P_{x^*}(\nabla f(x^*)+\lambda^*)=0.
\]
In particular, every primal accumulation point is stationary for~\eqref{eq:problem}, and $F(x^k)$ converges to a finite value shared by all primal accumulation points.
\end{theorem}

% Under Assumptions~\ref{ass:standing} and~\ref{ass:normal} alone, the same conclusions follow for any fixed $1<m<\sqrt{2}$ and any penalty satisfying~\eqref{eq:small-step-penalty}. Indeed, Lemma~\ref{lem:descent} shows that this choice enforces Assumption~\ref{ass:step-displacement}. Corollary~\ref{cor:complexity} gives the corresponding iteration bound.

\subsubsection{Boundedness and control of the multiplier increments}

Under \cref{ass:standing}, $\ell_f$ is finite and $F^*:=\min_{x\in\M}F(x)$ is attained. Every $s\in\partial g(y)$ satisfies $\norm{s}\leq\ell_g$. The constant $L_f$ bounds both the Lipschitz constant in \cref{ass:standing}\cref{part:objective} and the pullback constant in~\eqref{eq:pullback}.

\begin{lemma}\label{lem:bounded}
Suppose \cref{ass:standing} holds. Then the iterates $\{x^k,y^k,\lambda^k\}$ in \cref{alg:fixed} are bounded. More precisely, with $D:=\max_{x\in\M}\norm{x}$,
\[\begin{aligned}\norm{x^k}&\leq D,&\norm{v^k}&\leq(\ell_f+\ell_g)/\rho&&(k\geq0),\\\norm{\lambda^k}&\leq\ell_f+\ell_g&&&&(k\geq1),\\\norm{y^k}&\leq D+3(\ell_f+\ell_g)/\rho&&&&(k\geq2).\end{aligned}\]
\end{lemma}
\begin{proof}
For the $y$-subproblem in \cref{step:fixed-proximal}, its optimality condition is
\begin{equation}s^{k+1}=\lambda^k+\rho(x^k-y^{k+1})\in\partial g(y^{k+1}).\label{eq:prox-opt}\end{equation}
Therefore, $\norm{s^{k+1}}\leq\ell_g$. The tangent update in \cref{step:fixed-tangent} gives
\[\norm{v^k}=\frac1\rho\norm{P_{x^k}(\nabla f(x^k)+s^{k+1})}\leq\frac{\ell_f+\ell_g}\rho.\]
By the update of $v^k$ in \cref{step:fixed-tangent}, the multiplier update in \cref{step:fixed-multiplier} gives the exact identities
\begin{equation}\begin{aligned}\lambda^{k+1}&=s^{k+1}-P_{x^k}(\nabla f(x^k)+s^{k+1})=-\grad f(x^k)+Q_{x^k}s^{k+1}.\end{aligned}\label{eq:dual-identity}\end{equation}
Hence $\norm{\lambda^{k+1}}\leq\ell_f+\ell_g$. Since $\M$ is compact, we have $\norm{x^k}\leq D:=\max_{x\in\M}\norm{x}$ and, for $k\geq1$, $\norm{y^{k+1}}\leq\norm{x^k}+\norm{v^k}+\norm{(\lambda^{k+1}-\lambda^k)/\rho}\leq D+3(\ell_f+\ell_g)/\rho$. The finitely many initial terms are finite, hence the entire sequence $\{x^k,y^k,\lambda^k\}$ is bounded.
\end{proof}

The identity~\eqref{eq:dual-identity} explains why normal compatibility enters the estimate for the multiplier increments. The manifold step determines $P_{x^k}\lambda^{k+1}=-\grad f(x^k)$, whereas $Q_{x^k}\lambda^{k+1}$ is the normal projection of the subgradient selected at $y^{k+1}$. To compare consecutive multipliers, we therefore need to compare two subgradients at different auxiliary points after projecting them onto the same normal space.

At $y=z=x$, condition~\eqref{eq:normal} in particular requires
\begin{equation}Q_x(s-t)=0,\qquad s,t\in\partial g(x),\quad x\in\M.\label{eq:normal-necessary}\end{equation}
All subgradients at $x$ must therefore have the same normal projection. For example, take $\M$ to be the unit circle in $\R^2$ and $x=(0,1)$. For $g(u)=\norm{u}_1$, the subgradients at $x$ are $(a,1)$ with $\abs{a}\leq1$. Their common normal projection is $(0,1)$, and their differences are tangent. In contrast, for $g(u)=\abs{u_2-1}$ the subgradients $(0,1)$ and $(0,-1)$ at the same $x$ violate~\eqref{eq:normal-necessary}. The singleton condition~\eqref{eq:normal-necessary} alone does not give the off-manifold estimate in~\eqref{eq:normal}. 

\begin{remark}
A related structural property was established in~\cite[Lemma~2.4]{XLY21} for the $\ell_{2,1}$ regularizer on the Stiefel manifold: $x^\top d$ is independent of the choice of $d\in\partial g(x)$, implying uniqueness of the normal projection of subgradients at each feasible point. Our normal compatibility condition additionally requires quantitative control of normal projections of subgradient differences at potentially distinct, off-manifold points. We use this control to bound the ADMM multiplier increments and establish convergence with a fixed penalty parameter.
\end{remark}

For the subgradients selected by the proximal updates, $\norm{x^k-y^{k+1}}\leq(\ell_f+2\ell_g)/\rho$ for $k\geq1$. The coefficient of the second term in~\eqref{eq:normal} is therefore small for large $\rho$. For sufficiently large $\rho$, the resulting term proportional to $\norm{\lambda^{k+1}-\lambda^k}$ can be absorbed when the tangent and normal estimates are combined.

\begin{lemma}\label{lem:dual-increment}
Suppose \cref{ass:standing,ass:normal} hold. If $\rho\geq\rho_0:=2\kappa_N(\ell_f+2\ell_g)$, then there exists $C_\lambda>0$, independent of $\rho$ and the initial multiplier, such that, for every $k\geq1$,
\begin{equation}\norm{\lambda^{k+1}-\lambda^k}^2\leq C_\lambda\bigl(\norm{v^k}^2+\norm{v^{k-1}}^2+\norm{y^{k+1}-y^k}^2\bigr).\label{eq:dual-increment}\end{equation}
\end{lemma}
\begin{proof}
Fix $k\geq1$ and let $\delta^k:=\lambda^{k+1}-\lambda^k$. Then
\begin{equation}\norm{\delta^k}^2=\norm{P_{x^k}\delta^k}^2+\norm{Q_{x^k}\delta^k}^2.\label{eq:orthogonal}\end{equation}
We estimate the two components separately. The smoothness and compactness of $\M$ imply that the orthogonal projections satisfy
\begin{equation}\norm{P_x-P_w}_{\op}=\norm{Q_x-Q_w}_{\op}\leq c_P\norm{x-w}\qquad(x,w\in\M)\label{eq:projector-lip}\end{equation}
for some constant $c_P\geq0$. Combining \cref{step:fixed-tangent,step:fixed-multiplier} of \cref{alg:fixed} yields
\[P_{x^k}\lambda^{k+1}=-\grad f(x^k),\qquad P_{x^{k-1}}\lambda^k=-\grad f(x^{k-1}).\]
Consequently, $P_{x^k}\delta^k=-\grad f(x^k)+\grad f(x^{k-1})-(P_{x^k}-P_{x^{k-1}})\lambda^k$. Moreover, since $\grad f(x)=P_x\nabla f(x)$,
\[\begin{aligned}\grad f(x^k)-\grad f(x^{k-1})&=P_{x^k}(\nabla f(x^k)-\nabla f(x^{k-1}))+(P_{x^k}-P_{x^{k-1}})\nabla f(x^{k-1}).\end{aligned}\]
Using \cref{ass:standing}\cref{part:objective}, \eqref{eq:projector-lip}, and $\norm{\nabla f(x^{k-1})}\leq\ell_f$, we obtain
\[\norm{\grad f(x^k)-\grad f(x^{k-1})}\leq(L_f+c_P\ell_f)\norm{x^k-x^{k-1}}.\]
Together with $\norm{\lambda^k}\leq\ell_f+\ell_g$ in \cref{lem:bounded}, this yields
\begin{equation}\norm{P_{x^k}\delta^k}\leq\bigl[L_f+c_P(2\ell_f+\ell_g)\bigr]\norm{x^k-x^{k-1}}\leq C_T\norm{v^{k-1}},\label{eq:tangent-bound}\end{equation}
where $C_T:=M_1[L_f+c_P(2\ell_f+\ell_g)]$ and $M_1$ is the global constant from \cref{lem:retraction-pullback}. No upper bound on $M_1$ is needed for this estimate.

The optimality condition for the $y$-update in \cref{step:fixed-proximal}, together with the multiplier update in \cref{step:fixed-multiplier}, gives $s^{k+1}=\lambda^k+\rho(x^k-y^{k+1})=\lambda^{k+1}-\rho v^k\in\partial g(y^{k+1})$. In particular, using $\norm{\lambda^k}\leq\ell_f+\ell_g$ and $\norm{s^{k+1}}\leq\ell_g$, we have $\norm{x^k-y^{k+1}}\leq(\ell_f+2\ell_g)/\rho$. Applying the same identity at the preceding iteration gives $s^k=\lambda^k-\rho v^{k-1}\in\partial g(y^k)$, and hence $s^{k+1}-s^k=\delta^k-\rho(v^k-v^{k-1})$. Since $v^k\in T_{x^k}\M$ and $v^{k-1}\in T_{x^{k-1}}\M$, we have
\[Q_{x^k}\delta^k=Q_{x^k}(s^{k+1}-s^k)-\rho(Q_{x^k}-Q_{x^{k-1}})v^{k-1}.\]
Applying \cref{ass:normal} with $x=x^k$, $y=y^{k+1}$, and $z=y^k$, we obtain
\begin{align*}
\norm{Q_{x^k}\delta^k}&\leq\norm{Q_{x^k}(s^{k+1}-s^k)}+\rho\norm{(Q_{x^k}-Q_{x^{k-1}})v^{k-1}}\\
&\leq L_N\norm{y^{k+1}-y^k}+\frac{\kappa_N(\ell_f+2\ell_g)}\rho\norm{s^{k+1}-s^k}+c_P(\ell_f+\ell_g)\norm{x^k-x^{k-1}}\\
&\leq L_N\norm{y^{k+1}-y^k}+\frac{\kappa_N(\ell_f+2\ell_g)}\rho\norm{\delta^k}+\kappa_N(\ell_f+2\ell_g)\norm{v^k}\\
&\quad+\bigl(\kappa_N(\ell_f+2\ell_g)+c_PM_1(\ell_f+\ell_g)\bigr)\norm{v^{k-1}}.
\end{align*}
The second inequality follows from~\eqref{eq:projector-lip} and the bound $\rho\norm{v^{k-1}}\leq\ell_f+\ell_g$ established in \cref{lem:bounded}. The last inequality uses~\eqref{eq:retraction-lip}. Therefore,
\begin{equation}\begin{aligned}\norm{Q_{x^k}\delta^k}&\leq\frac{\kappa_N(\ell_f+2\ell_g)}\rho\norm{\delta^k}+C_N\bigl(\norm{y^{k+1}-y^k}+\norm{v^k}+\norm{v^{k-1}}\bigr),\end{aligned}\label{eq:normal-bound}\end{equation}
where $C_N:=\max\{L_N,\kappa_N(\ell_f+2\ell_g)+c_PM_1(\ell_f+\ell_g)\}$.

Since $\rho\geq2\kappa_N(\ell_f+2\ell_g)$, squaring~\eqref{eq:normal-bound} and using $(a+b)^2\leq2a^2+2b^2$ and $(a+b+c)^2\leq3(a^2+b^2+c^2)$ gives
\begin{align*}\norm{Q_{x^k}\delta^k}^2&\leq2\left(\frac{\kappa_N(\ell_f+2\ell_g)}\rho\right)^2\norm{\delta^k}^2+6C_N^2\bigl(\norm{y^{k+1}-y^k}^2+\norm{v^k}^2+\norm{v^{k-1}}^2\bigr)\\&\leq\tfrac12\norm{\delta^k}^2+6C_N^2\bigl(\norm{y^{k+1}-y^k}^2+\norm{v^k}^2+\norm{v^{k-1}}^2\bigr).\end{align*}
Substituting this estimate and~\eqref{eq:tangent-bound} into~\eqref{eq:orthogonal}, and moving $\tfrac12\norm{\delta^k}^2$ to the left-hand side, yields
\[\norm{\delta^k}^2\leq2C_T^2\norm{v^{k-1}}^2+12C_N^2\bigl(\norm{y^{k+1}-y^k}^2+\norm{v^k}^2+\norm{v^{k-1}}^2\bigr).\]
Therefore, \eqref{eq:dual-increment} holds with $C_\lambda:=2C_T^2+12C_N^2.$
% \begin{equation}C_\lambda:=2C_T^2+12C_N^2. \label{eq:dual-constant}\end{equation}
Both $C_T$ and $C_N$ depend only on the problem data and the geometric constants, so $C_\lambda$ is independent of $\rho$ and the initial multiplier.
\end{proof}

\subsubsection{Sufficient decrease of the potential}

The tangent step contributes $-\rho\norm{v^k}^2$ to the change in the augmented Lagrangian, while the quadratic penalty contributes $\frac{\rho}{2}\norm{x^{k+1}-x^k}^2$.  %\update{If $\norm{x^{k+1}-x^k}\leq m\norm{v^k}$ with $m<\sqrt{2}$, their sum is at most $-(1-m^2/2)\rho\norm{v^k}^2$.}{} 
In view of \cref{ass:displacement}, their sum is at most $-c_1\rho\norm{v^k}^2$, where $c_1=1-M_1^2/2$. The positive margin $c_1$ makes it possible to dominate the remaining terms by increasing $\rho$.

% \zdcomm{The \cref{lem:descent} now has the condition of $\rho$ moved to the earlier subsection, and the previous Assumption 3.3 on iterative displacement is now given inside the proof as a consequence of the current Assumption 3.3 on retraction displacement.} 

\begin{lemma}\label{lem:descent}
Suppose \crefrange{ass:standing}{ass:displacement} hold. Set $c_1:=1-M_1^2/2$ and fix $\rho>0$ satisfying~\eqref{eq:threshold}. Define
\begin{equation}
E_k:=\cL_\rho(x^k,y^k,\lambda^k)+\frac{c_1\rho}{4}\norm{v^{k-1}}^2,\qquad k\geq1.\label{eq:potential}
\end{equation}
Then, for every $k\geq2$,
\begin{equation}
E_{k+1}-E_k\leq-\frac{c_1\rho}{4}\norm{v^k}^2-\frac{\rho}{4}\norm{y^{k+1}-y^k}^2-\frac{1}{\rho}\norm{\lambda^{k+1}-\lambda^k}^2.\label{eq:descent}
\end{equation}
\end{lemma}
\begin{proof}
% \addtxt{
Under \cref{ass:displacement}, applying~\eqref{eq:retraction-lip} to $x^k\in\M$ and $v^k\in \T_{x^k}\M$ gives $\norm{x^{k+1}-x^k}=\norm{R_{x^k}(v^k)-x^k}\leq M_1\norm{v^k}$. Fix $k\geq2$. First, the $y$-update in \cref{step:fixed-proximal} gives $\lambda^k+\rho(x^k-y^{k+1})\in\partial g(y^{k+1})$. Hence, by the convexity of $g$,
\begin{equation}\begin{aligned}&\cL_\rho(x^k,y^{k+1},\lambda^k)-\cL_\rho(x^k,y^k,\lambda^k)\\&=g(y^{k+1})-g(y^k)+\ip{\lambda^k+\rho(x^k-y^{k+1})}{y^k-y^{k+1}}-\frac\rho2\norm{y^{k+1}-y^k}^2\\&\leq-\frac\rho2\norm{y^{k+1}-y^k}^2.\end{aligned}\label{eq:y-descent}\end{equation}
Second, the $x$-update in \cref{step:fixed-tangent} implies $-\grad f(x^k)=\rho v^k+P_{x^k}(\lambda^k+\rho(x^k-y^{k+1}))$. Since $v^k\in T_{x^k}\M$ and $x^{k+1}=R_{x^k}(v^k)$, \cref{lem:retraction-pullback} yields
\[\begin{aligned}f(x^{k+1})-f(x^k)&\leq\ip{\grad f(x^k)}{v^k}+\frac{L_f}{2}\norm{v^k}^2\\&=\left(\frac{L_f}{2}-\rho\right)\norm{v^k}^2-\ip{\lambda^k+\rho(x^k-y^{k+1})}{v^k}.\end{aligned}\]
Moreover, the Lipschitz continuity of $g$ gives $\norm{\lambda^k+\rho(x^k-y^{k+1})}\leq\ell_g$. Using~\eqref{eq:retraction-remainder} and the displacement bound above, we obtain
\begin{equation}
  \begin{aligned}
    &\cL_\rho(x^{k+1},y^{k+1},\lambda^k)-\cL_\rho(x^k,y^{k+1},\lambda^k)\\
    &=f(x^{k+1})-f(x^k)+\ip{\lambda^k+\rho(x^k-y^{k+1})}{x^{k+1}-x^k}+\frac\rho2\norm{x^{k+1}-x^k}^2\\
    &\leq\left(\frac{L_f}{2}-\rho\right)\norm{v^k}^2+\ip{\lambda^k+\rho(x^k-y^{k+1})}{x^{k+1}-x^k-v^k}+\frac\rho2\norm{x^{k+1}-x^k}^2\\
    &\leq\left(\frac{L_f}{2}-\rho+\ell_gM_2+\frac{\rho M_1^2}{2}\right)\norm{v^k}^2\\
    &=\left(-c_1\rho+\frac{L_f}{2}+\ell_gM_2\right)\norm{v^k}^2.
  \end{aligned}\label{eq:x-descent}
\end{equation}
Third, the multiplier update in \cref{step:fixed-multiplier} gives $\lambda^{k+1}-\lambda^k=\rho(x^k+v^k-y^{k+1})$, and consequently, $x^{k+1}-y^{k+1}=(\lambda^{k+1}-\lambda^k)/\rho+x^{k+1}-x^k-v^k$. By \cref{lem:bounded}, $\norm{\lambda^{k+1}-\lambda^k}\leq\norm{\lambda^{k+1}}+\norm{\lambda^k}\leq2(\ell_f+\ell_g)$. Combining this bound with~\eqref{eq:retraction-remainder}, we obtain
\begin{equation}\begin{aligned}&\cL_\rho(x^{k+1},y^{k+1},\lambda^{k+1})-\cL_\rho(x^{k+1},y^{k+1},\lambda^k)\\&=\ip{\lambda^{k+1}-\lambda^k}{x^{k+1}-y^{k+1}}\\&=\frac1\rho\norm{\lambda^{k+1}-\lambda^k}^2+\ip{\lambda^{k+1}-\lambda^k}{x^{k+1}-x^k-v^k}\\&\leq\frac1\rho\norm{\lambda^{k+1}-\lambda^k}^2+2(\ell_f+\ell_g)M_2\norm{v^k}^2.\end{aligned}\label{eq:lambda-increase}\end{equation}
Adding~\eqref{eq:y-descent}-\eqref{eq:lambda-increase} and recalling the definition of $c_1$ and $A_0$, we have
\[\begin{aligned}&\cL_\rho(x^{k+1},y^{k+1},\lambda^{k+1})-\cL_\rho(x^k,y^k,\lambda^k)\\&\leq(-c_1\rho+A_0)\norm{v^k}^2-\frac\rho2\norm{y^{k+1}-y^k}^2+\frac1\rho\norm{\lambda^{k+1}-\lambda^k}^2.\end{aligned}\]
Consequently, by~\eqref{eq:potential},
\[\begin{aligned}&E_{k+1}-E_k+\frac1\rho\norm{\lambda^{k+1}-\lambda^k}^2\\&\leq\left(-\frac{3c_1\rho}{4}+A_0\right)\norm{v^k}^2-\frac{c_1\rho}{4}\norm{v^{k-1}}^2-\frac\rho2\norm{y^{k+1}-y^k}^2+\frac2\rho\norm{\lambda^{k+1}-\lambda^k}^2.\end{aligned}\]
Since $\rho\geq\rho_0$, \cref{lem:dual-increment} implies
\[\begin{aligned}&E_{k+1}-E_k+\frac1\rho\norm{\lambda^{k+1}-\lambda^k}^2\\&\leq\left(-\frac{3c_1\rho}{4}+A_0+\frac{2C_\lambda}\rho\right)\norm{v^k}^2+\left(\frac{2C_\lambda}\rho-\frac{c_1\rho}{4}\right)\norm{v^{k-1}}^2\\&\quad-\left(\frac\rho2-\frac{2C_\lambda}\rho\right)\norm{y^{k+1}-y^k}^2.\end{aligned}\]
Finally, \eqref{eq:threshold} gives
\[c_1\rho^2-2A_0\rho-4C_\lambda\geq0,\qquad c_1\rho^2\geq8C_\lambda.\]
Hence,
\[A_0+\frac{2C_\lambda}\rho\leq\frac{c_1\rho}{2},\qquad\frac{2C_\lambda}\rho\leq\frac{c_1\rho}{4}\leq\frac\rho4,\]
where the last inequality follows from $0<c_1<1$. Substituting these estimates into the preceding inequality yields
\[E_{k+1}-E_k\leq-\frac{c_1\rho}{4}\norm{v^k}^2-\frac\rho4\norm{y^{k+1}-y^k}^2-\frac1\rho\norm{\lambda^{k+1}-\lambda^k}^2,\]
which proves~\eqref{eq:descent}.
\end{proof}

\subsubsection{Convergence and iteration complexity}
We now prove \cref{thm:fixed} by summing the decrease estimate~\eqref{eq:descent} and then passing to the limit in the update identities.
\begin{proof}
We first show that
\begin{equation}\sum_{k=0}^\infty\bigl(\norm{v^k}^2+\norm{x^{k+1}-x^k}^2+\norm{y^{k+1}-y^k}^2+\norm{\lambda^{k+1}-\lambda^k}^2\bigr)<\infty.\label{eq:summability}\end{equation}
To this end, we establish a lower bound for the potential function. By the definition of $\F^*$, the Lipschitz continuity of $g$, and $\norm{\lambda^k}\leq\ell_f+\ell_g$, we have, for $k\geq1$,
\begin{equation}\begin{aligned}E_k&\geq\cL_\rho(x^k,y^k,\lambda^k)\\&=F(x^k)+g(y^k)-g(x^k)+\ip{\lambda^k}{x^k-y^k}+\frac\rho2\norm{x^k-y^k}^2\\&\geq\F^*-(\ell_f+2\ell_g)\norm{x^k-y^k}+\frac\rho2\norm{x^k-y^k}^2\\&\geq\F^*-\frac{(\ell_f+2\ell_g)^2}{2\rho}>-\infty.\end{aligned}\label{eq:lower-bound}\end{equation}
\Cref{lem:descent} gives~\eqref{eq:descent} at every $k\geq2$. Hence $\{E_k\}_{k\geq2}$ is nonincreasing. Together with~\eqref{eq:lower-bound}, this implies that $E_k\longrightarrow E_\infty\in\R$. Summing~\eqref{eq:descent} from $k=2$ to $N$ gives
\[\begin{aligned}&\frac{c_1\rho}{4}\sum_{k=2}^N\norm{v^k}^2+\frac\rho4\sum_{k=2}^N\norm{y^{k+1}-y^k}^2+\frac1\rho\sum_{k=2}^N\norm{\lambda^{k+1}-\lambda^k}^2\\&\leq E_2-E_{N+1}\leq E_2-\F^*+\frac{(\ell_f+2\ell_g)^2}{2\rho}.\end{aligned}\]
Since $c_1>0$ and $\rho>0$ are fixed, letting $N\to\infty$ proves square summability of $v^k$, $y^{k+1}-y^k$, and $\lambda^{k+1}-\lambda^k$ over $k\geq2$. Moreover, $\sum_{k=2}^\infty\norm{x^{k+1}-x^k}^2\leq M_1^2\sum_{k=2}^\infty\norm{v^k}^2<\infty$. Adding the finitely many initial terms proves~\eqref{eq:summability}. In particular,
\begin{equation}v^k\to0,\quad x^{k+1}-x^k\to0,\quad y^{k+1}-y^k\to0,\quad\lambda^{k+1}-\lambda^k\to0.\label{eq:vanishing}\end{equation}
Next, the multiplier update gives, for $k\geq1$,
\[x^k-y^k=\frac{\lambda^k-\lambda^{k-1}}\rho+x^k-x^{k-1}-v^{k-1}.\]
Hence, by~\eqref{eq:retraction-remainder} and~\eqref{eq:vanishing},
\begin{equation}\norm{x^k-y^k}\leq\frac{\norm{\lambda^k-\lambda^{k-1}}}\rho+M_2\norm{v^{k-1}}^2\longrightarrow0.\label{eq:feasibility}\end{equation}
By \cref{lem:bounded}, the sequence $\{(x^k,y^k,\lambda^k)\}$ is bounded and therefore has accumulation points. Let $(x^*,y^*,\lambda^*)$ be any accumulation point. By compactness of $\M$ and~\eqref{eq:feasibility}, $x^*=y^*\in\M$. The update rules imply
\[\begin{gathered}\lambda^k-\rho v^{k-1}=\lambda^{k-1}+\rho(x^{k-1}-y^k)\in\partial g(y^k),\\ P_{x^k}(\nabla f(x^k)+\lambda^k)=-P_{x^k}(\lambda^{k+1}-\lambda^k).\end{gathered}\]
Passing to the limit along a subsequence converging to $(x^*,y^*,\lambda^*)$, using~\eqref{eq:vanishing}, the closedness of the graph of $\partial g$, and the continuity of $\nabla f$ and $x\mapsto P_x$, yields $\lambda^*\in\partial g(y^*)$ and $P_{x^*}(\nabla f(x^*)+\lambda^*)=0$. Thus $(x^*,y^*,\lambda^*)$ satisfies the first-order optimality conditions. Finally, \eqref{eq:potential} and $v^{k-1}\to0$ give $\cL_\rho(x^k,y^k,\lambda^k)\longrightarrow E_\infty$. By the Lipschitz continuity of $g$, boundedness of $\lambda^k$, and~\eqref{eq:feasibility},
\[\abs{\cL_\rho(x^k,y^k,\lambda^k)-F(x^k)}\leq(\ell_f+2\ell_g)\norm{x^k-y^k}+\frac\rho2\norm{x^k-y^k}^2\longrightarrow0.\]
Hence $F(x^k)\to E_\infty$, and continuity of $F$ implies $F(x^*)=E_\infty$ at every accumulation point. This completes the proof.
\end{proof}

\begin{corollary}[Iteration complexity]\label{cor:complexity}
Under the assumptions of \cref{thm:fixed}, let $B:=\ell_f+\ell_g$, $D:=E_2-F^*+(\ell_f+2\ell_g)^2/(2\rho)$, and let $C_T$ be the constant in~\eqref{eq:tangent-bound}. For every integer $N\geq2$,
\begin{equation}\label{eq:complexity}
\min_{3\leq j\leq N+1}\mathcal R(x^j,y^j,\lambda^j)^2
\leq\frac{D}{N-1}\left[\frac{4}{c_1\rho}\left(C_T^2+\rho^2+\frac{2M_2^2B^2}{\rho^2}\right)+\frac2\rho\right].
\end{equation}
Consequently, with $\rho$ fixed as in \cref{thm:fixed} independently of $\varepsilon$, RADMM-F finds an $\varepsilon$-approximate KKT point in $O(\varepsilon^{-2})$ iterations.
\end{corollary}
\begin{proof}
The multiplier identity gives $P_{x^k}(\nabla f(x^k)+\lambda^{k+1})=0$. Comparing this identity at $x^k$ with the residual at $x^{k+1}$, the Lipschitz estimates for $\nabla f$ and $P_x$, the multiplier bound, and~\eqref{eq:retraction-lip} yield
\[\norm{P_{x^{k+1}}(\nabla f(x^{k+1})+\lambda^{k+1})}\leq [L_f+c_P(2\ell_f+\ell_g)]\norm{x^{k+1}-x^k}\leq C_T\norm{v^k}.\]
Moreover, $\lambda^{k+1}-\rho v^k\in\partial g(y^{k+1})$, and the multiplier update together with the retraction remainder gives
\[\operatorname{dist}(\lambda^{k+1},\partial g(y^{k+1}))\leq\rho\norm{v^k},\qquad
\norm{x^{k+1}-y^{k+1}}\leq\frac{\norm{\lambda^{k+1}-\lambda^k}}\rho+M_2\norm{v^k}^2.\]
Since $\norm{v^k}\leq B/\rho$, these bounds imply
\[\mathcal R(x^{k+1},y^{k+1},\lambda^{k+1})^2\leq\left(C_T^2+\rho^2+\frac{2M_2^2B^2}{\rho^2}\right)\norm{v^k}^2+\frac2{\rho^2}\norm{\lambda^{k+1}-\lambda^k}^2.\]
Summing~\eqref{eq:descent} over $k=2,\ldots,N$ and using~\eqref{eq:lower-bound} gives $\sum_{k=2}^N\norm{v^k}^2\leq4D/(c_1\rho)$ and $\sum_{k=2}^N\norm{\lambda^{k+1}-\lambda^k}^2\leq\rho D$. Averaging the preceding residual estimate proves~\eqref{eq:complexity}.
\end{proof}

\section{An Adaptive Penalty Strategy}\label{sec:adaptive}
The convergence analysis above requires the penalty parameter $\rho$ to be sufficiently large. However, the corresponding theoretical lower bound involves constants that may be difficult to estimate in practice. Moreover, an excessively large penalty parameter may slow down the algorithm, since $\norm{v^k}\leq(\ell_f+\ell_g)/\rho$. On the other hand, a small penalty parameter may fail to provide sufficient descent. These considerations motivate an adaptive strategy that increases $\rho$ only when a computable descent condition is violated.

Suppose \cref{ass:displacement} holds with a known constant $M_1$, and set $c_1:=1-M_1^2/2\in(0,1)$. During a stage with a fixed penalty parameter $\rho$, define
\begin{equation}E_k:=\cL_\rho(x^k,y^k,\lambda^k)+\frac{c_1\rho}{4}\norm{v^{k-1}}^2,\label{eq:adaptive-potential}\end{equation}
whenever $v^{k-1}$ was computed using this same value of $\rho$. We keep $\rho$ unchanged whenever the trial iterate satisfies
\begin{equation}E_{k+1}-E_k\leq-\frac{c_1\rho}{4}\norm{v^k}^2-\frac\rho4\norm{y^{k+1}-y^k}^2-\frac1\rho\norm{\lambda^{k+1}-\lambda^k}^2.\label{eq:adaptive-descent}\end{equation}
Both potential values in this test are evaluated using the current value of $\rho$. If the test fails, we increase $\rho$ and start a new stage from the current accepted iterate.

The first two updates of each stage are accepted without checking~\eqref{eq:adaptive-descent}. This ensures that the consecutive iterates used in \cref{lem:dual-increment} are generated with the same penalty parameter. In particular, a direction computed in the preceding stage is never used in the descent test. Changing $\rho$ does not require resetting $y^k$ or $\lambda^k$.

We first show that the descent test is guaranteed once the penalty parameter is sufficiently large.
\begin{algorithm}[t]
\caption{A Riemannian ADMM with an adaptive penalty (RADMM-AdaF)}\label{alg:adaptive}
\textbf{Input:} $(x^0,y^0,\lambda^0)$ with $x^0\in\M$, an initial penalty $\rho_{\mathrm{init}}>0$, an increase factor $\tau>1$, and $c_1=1-M_1^2/2$ from \cref{ass:displacement}.\\
\textbf{Initialization:} Set $\rho=\rho_{\mathrm{init}}$, $k=0$, and $j=0$, where $j$ counts the accepted updates since the most recent initialization or change of $\rho$.\\
\textbf{Repeat until the stopping criterion is satisfied:}
\begin{enumerate}
\item\label[algstep]{step:adaptive-proximal} Compute the trial update $y^{k+1}=\argmin_y\cL_\rho(x^k,y,\lambda^k)=\prox_{g/\rho}(x^k+\lambda^k/\rho)$.
\item\label[algstep]{step:adaptive-tangent} Compute the tangent direction
\[v^k=-\frac1\rho\grad_x\cL_\rho(x^k,y^{k+1},\lambda^k)=-\frac1\rho\bigl[\grad f(x^k)+P_{x^k}(\lambda^k+\rho(x^k-y^{k+1}))\bigr],\]
and compute the trial update $x^{k+1}=R_{x^k}(v^k)$.
\item\label[algstep]{step:adaptive-multiplier} Compute the trial update $\lambda^{k+1}=\lambda^k+\rho(x^k+v^k-y^{k+1})$.
\item\label[algstep]{step:adaptive-test} If $j\geq2$, check~\eqref{eq:adaptive-descent}, using~\eqref{eq:adaptive-potential} to evaluate $E_k$ and the trial value $E_{k+1}$. If the test fails, discard the trial updates, retain $(x^k,y^k,\lambda^k)$, and set
\[\rho\leftarrow\tau\rho,\qquad j\leftarrow0.\]
Return to \cref{step:adaptive-proximal} without changing $k$.
\item\label[algstep]{step:adaptive-accept} Accept $(x^{k+1},y^{k+1},\lambda^{k+1})$ and $v^k$, and set $k\leftarrow k+1$, $j\leftarrow j+1$.
\end{enumerate}
\end{algorithm}
\begin{lemma}\label{lem:adaptive-descent}
Suppose \crefrange{ass:standing}{ass:displacement} hold. Let $\bar\rho$ be the threshold defined in~\eqref{eq:threshold} with $c_1=1-M_1^2/2$. If a stage uses a fixed penalty parameter $\rho\geq\bar\rho$, then~\eqref{eq:adaptive-descent} holds at every trial step with $j\geq2$.
\end{lemma}
\begin{proof}
Let $K$ denote the starting index of the current stage. Up to and including the current trial step, the updates within this stage follow \cref{alg:fixed} with the fixed penalty $\rho$ and initial point $(x^K,y^K,\lambda^K)$. The global displacement constant $M_1$ applies to every trial step, so the threshold $\bar\rho$ is the same for every stage and is independent of its initial point. Applying \cref{lem:descent} with the local index $j=k-K$ gives~\eqref{eq:adaptive-descent} for every trial step with $j\geq2$.
\end{proof}
\begin{lemma}\label{lem:finite-increases}
Under the assumptions of \cref{lem:adaptive-descent}, let $\rho_{\mathrm{init}}>0$ and $\tau>1$. \Cref{alg:adaptive} increases the penalty parameter at most
\begin{equation}\max\left\{0,\left\lceil\frac{\log(\bar\rho/\rho_{\mathrm{init}})}{\log\tau}\right\rceil\right\}\label{eq:increase-count}\end{equation}
times. Consequently, along any infinite run, the penalty parameter becomes constant after finitely many accepted iterations.
\end{lemma}
\begin{proof}
After $m$ increases, the penalty parameter equals $\tau^m\rho_{\mathrm{init}}$. Once this value reaches $\bar\rho$, \cref{lem:adaptive-descent} guarantees that every subsequent descent test is satisfied. No further increase can therefore occur, which proves~\eqref{eq:increase-count}.
\end{proof}
The final penalty parameter may be smaller than $\bar\rho$. Nevertheless, the accepted iterates satisfy the descent test after the first two updates of the final stage. This suffices to recover the convergence conclusions established for the fixed-penalty algorithm.
\begin{theorem}\label{thm:adaptive}
Suppose \cref{ass:standing,ass:normal} hold and the retraction satisfies \cref{ass:displacement}. Let $\rho_{\mathrm{init}}>0$ and $\tau>1$. For any infinite sequence of accepted iterates generated by \cref{alg:adaptive}, the iterates are bounded and
\begin{equation}\sum_{k=0}^\infty\bigl(\norm{v^k}^2+\norm{x^{k+1}-x^k}^2+\norm{y^{k+1}-y^k}^2+\norm{\lambda^{k+1}-\lambda^k}^2\bigr)<\infty.\label{eq:adaptive-summability}\end{equation}
Moreover, $x^k-y^k\to0$, every accumulation point of $(x^k,y^k,\lambda^k)$ satisfies~\eqref{eq:kkt}, and $F(x^k)$ converges to a finite value shared by all primal accumulation points.
\end{theorem}
\begin{proof}
By \cref{lem:finite-increases}, there exist $K\geq0$ and $\rho_\star>0$ such that the final stage starts at iteration $K$ and uses the fixed penalty $\rho_\star$ throughout. \Cref{lem:bounded}, applied to this stage, gives boundedness of the tail sequence. The entire sequence is therefore bounded.

For every $k\geq K+2$, the accepted iterates satisfy~\eqref{eq:adaptive-descent} with $\rho=\rho_\star$. Moreover, the lower-bound argument in~\eqref{eq:lower-bound} gives
\begin{equation}E_k\geq F^*-\frac{(\ell_f+2\ell_g)^2}{2\rho_\star}.\label{eq:adaptive-lower}\end{equation}
Thus, $\{E_k\}_{k\geq K+2}$ is nonincreasing and converges to a finite limit. Summing~\eqref{eq:adaptive-descent}, using~\eqref{eq:retraction-lip}, and adding the finitely many initial terms yields~\eqref{eq:adaptive-summability}. In particular, all the increments appearing in~\eqref{eq:adaptive-summability} tend to zero.

The remaining arguments in the proof of \cref{thm:fixed} apply to the final stage with $\rho=\rho_\star$: the multiplier update and the retraction remainder estimate give $x^k-y^k\to0$; the update identities and closedness of the graph of $\partial g$ yield~\eqref{eq:kkt} at every accumulation point; and the difference $\cL_{\rho_\star}(x^k,y^k,\lambda^k)-F(x^k)$ tends to zero, proving convergence of the objective values.

These arguments require only a fixed positive penalty, boundedness, vanishing increments, and convergence of the potential, all of which have been established above. They do not require $\rho_\star\geq\bar\rho$.
\end{proof}

\section{Verification of the normal compatibility condition}\label{sec:compatibility}
This section verifies \cref{ass:normal} for several classes of regularizers and manifolds. 

% We derive a normal-space criterion for group norms and apply it to matrix
% and tensor manifolds. We also verify the displacement bound \eqref{eq:retraction-lip} for the
% retractions used below.

\subsection{Group norm regularizers}
We first establish an elementary estimate for subgradients of the Euclidean norm in \cref{lem:norm-estimate}. Applied block-wise, this estimate will be used to derive a sufficient condition for normal compatibility with group norm regularizers in \cref{prop:groups}.

\begin{lemma}\label{lem:norm-estimate}
If $a,b\in\mathbb R^d$, $\mu>0$, $u\in\mu\partial\|a\|_2$, and
$w\in\mu\partial\|b\|_2$, then
\begin{equation}\label{eq:norm-estimate}
  \|a\|_2\,\|u-w\|_2\le 2\mu\|a-b\|_2 .
\end{equation}
\end{lemma}
\begin{proof}
It is easy to verify that $\|a\|_2 u=\mu a$ and $\|b\|_2 w=\mu b$ hold for any $a, b \in \mathbb{R}^d$.
Thus $\|a\|_2(u-w)=\mu(a-b)+(\|b\|_2-\|a\|_2)w$. Therefore,~\eqref{eq:norm-estimate} follows
from $\|w\|_2\le\mu$ and the triangle inequality.
\end{proof}

\begin{proposition}[Group norm criterion]\label{prop:groups}
Let $E=\bigoplus_{a=1}^m E_a$ be an orthogonal decomposition, and write
$x_a$ for the component of $x$ in $E_a$. Consider
\begin{equation}\label{eq:group-norm}
  g(x)=\sum_{a=1}^m\mu_a\|x_a\|,\qquad \mu_a>0 .
\end{equation}
Suppose that, for some $\kappa\ge0$, every $x\in\mathcal M$ and
$w\in \mathrm{N}_x\mathcal M$ satisfy
\begin{equation}\label{eq:normal-groups}
  \|w_a\|\le\kappa\|x_a\|\,\|w\|\qquad (a=1,\ldots,m).
\end{equation}
Then $g$ is convex and globally Lipschitz with $\ell_g=(\sum_a\mu_a^2)^{1/2}$.
For $x\in\mathcal M$, $y,z\in E$, $s\in\partial g(y)$ and $t\in\partial g(z)$,
\begin{equation}\label{eq:groups-compatibility}
  \|Q_x(s-t)\|\le 2\kappa\ell_g\|y-z\|+\kappa\|x-y\|\,\|s-t\|.
\end{equation}
Thus \cref{ass:normal} holds with $(L_N,\kappa_N)=(2\kappa\ell_g,\kappa)$.
\end{proposition}
\begin{proof}
Convexity follows blockwise, and Cauchy--Schwarz gives
$|g(y)-g(z)|\le\sum_a\mu_a\|y_a-z_a\|\le\ell_g\|y-z\|$.
Set $h=s-t$. By separability and Lemma~\ref{lem:norm-estimate},
\begin{equation}\label{eq:radmm-blocksub}
  \|y_a\|\,\|h_a\|\le 2\mu_a\|y_a-z_a\|.
\end{equation}
The orthogonal normal projection satisfies
\begin{equation}\label{eq:radmm-normalpair}
  \|Q_x h\|=\sup_{w\in \mathrm{N}_x\mathcal M,\ \|w\|\le1}|\langle w,h\rangle|.
\end{equation}
For each such $w$, \eqref{eq:normal-groups} bounds the inner product by
$\kappa\sum_a(\|y_a\|+\|x_a-y_a\|)\|h_a\|$. Applying
\eqref{eq:radmm-blocksub} to the first term and Cauchy--Schwarz to both
sums gives \eqref{eq:groups-compatibility}.
\end{proof}

\subsection{The Stiefel manifold}
\begin{remark}\label{rem:radmm-strows}
On $\operatorname{St}(n,p)=\{X\in\mathbb R^{n\times p}:X^\top X=I_p\}$,
every vector in $\mathrm{N}_X \operatorname{St}(n,p)$ has the form $W=XA$ with $A=A^\top$.
Since $\|A\|_F=\|W\|_F$, each row satisfies
$\|W_{i:}\|_2\le\|X_{i:}\|_2\|W\|_F$. Hence
$g(X)=\mu\sum_i\|X_{i:}\|_2$ satisfies \cref{ass:normal} with $(L_N,\kappa_N)=(2\mu\sqrt n,1)$ by \cref{prop:groups}.
\end{remark}

\begin{proposition}[Entrywise $\ell_1$ on the Stiefel manifold]\label{prop:l1-limit}
For $n\ge p\ge2$ and $\mu>0$, $g(X)=\mu\|X\|_1$ violates \cref{ass:normal}.
\end{proposition}
\begin{proof}
Set $X_0=[I_p;0]$, and let $E_{ij}$ denote a coordinate matrix.
Both $S=\mu(X_0+E_{12})$ and $T=\mu(X_0-E_{12})$ belong to $\partial g(X_0)$.
Since $Q_X (S-T)=X\operatorname{sym}(X^\top (S-T))$,
$Q_{X_0}(S-T)=\mu(E_{12}+E_{21})\ne0$, contradicting \eqref{eq:normal-necessary}.
\end{proof}
For $p=1$, the entrywise norm coincides with the row penalty in
Remark~\ref{rem:radmm-strows}. For $p\ge2$, the counterexample limits the
scope of the convergence guarantee.

\begin{remark}\label{rem:radmm-polar}
The polar retraction $R_X(V)=(X+V)D$, $D=(I_p+V^\top V)^{-1/2}$,
satisfies \eqref{eq:retraction-lip} with $M_1=1$~\cite[Lemma~1]{LCD21}. The same estimate holds for
complex Stiefel matrices. Specifically, $X^*V$ is skew-Hermitian and $D$ is Hermitian, so $\operatorname{Re}\operatorname{tr}(X^*VD)=0$, where $*$ denotes conjugate transpose. Hence
$
 \|R_X(V)-X\|_F^2=2\operatorname{tr}(I_p-D)\le\|V\|_F^2,
$
by $2(1-(1+t)^{-1/2})\le t$ for each eigenvalue $t\ge0$ of $V^*V$.
\end{remark}

\subsection{The oblique manifold}
\begin{remark}\label{rem:radmm-obnormal}
On $\operatorname{Ob}(n,p)=\{X\in\R^{n\times p}:\mathrm{diag}(X^\top X)=\bm1_p\}=\{X\in\R^{n\times p}:\|X_{:j}\|_2=1,\ j=1,\ldots,p\}$,
a vector in $\mathrm{N}_X \operatorname{Ob}(n,p)$ has the form $W=X\operatorname{Diag}(a)$ for $a\in\mathbb R^p$~\cite{AG06}. The unit column norms give $\|W\|_F=\|a\|_2$.
\end{remark}
\begin{proposition}\label{prop:oblique}
Every partition of the entries of $X\in\operatorname{Ob}(n,p)$ satisfies
\eqref{eq:normal-groups} with $\kappa=1$. In particular, the row penalty
$\mu\|X\|_{2,1}$ and the entrywise penalty $\mu\|X\|_1$ satisfy
\cref{ass:normal} with $(L_N, \kappa_N) = (2\mu\sqrt n, 1)$ and $(L_N, \kappa_N) = (2\mu\sqrt{np}, 1)$, respectively.
% $\kappa_N=1$ and $L_N=2\mu\sqrt n$ and $2\mu\sqrt{np}$, respectively.
\end{proposition}
\begin{proof}
Remark~\ref{rem:radmm-obnormal} gives $|W_{ij}|=|X_{ij}a_j|\le
|X_{ij}|\,\|W\|_F$. Squaring and summing over any coordinate group gives
\eqref{eq:normal-groups}. Apply Proposition~\ref{prop:groups} to rows
and singletons.
\end{proof}
\begin{remark}\label{rem:oblique-retraction}
Column normalization~\cite{AG06} gives
$R_X(V)_{:j}=(X_{:j}+V_{:j})/(1+\|V_{:j}\|_2^2)^{1/2}$, since
$X_{:j}^\top V_{:j}=0$. Applying Remark~\ref{rem:radmm-polar} to each
column and summing the squared bounds gives \eqref{eq:retraction-lip} with $M_1=1$.
\end{remark}

\subsection{Tensor manifolds and slice sparsity}\label{sec:radmm-tensor}
% Consider $\mathcal X \in \mathbb{R}^{n \times p \times q}$. 
We use the unnormalized discrete Fourier transform along the third mode. %, denoting transformed frontal slices by $\widehat X^{(j)}$.
Write $\widehat X^{(j)}$ for the $j$th transformed frontal slice of a tensor $\mathcal X$,
and similarly for other tensors. We also write $X_j:=\widehat X^{(j)}$ and use the same convention for the Fourier slices of other tensors. The t-product and t-transpose satisfy
\begin{equation}\label{eq:radmm-fourier}
  (\widehat{\mathcal A*\mathcal B})^{(j)}=\widehat{A}^{(j)} \widehat{B}^{(j)},\qquad
  (\widehat{\mathcal{X}^\top})^{(j)}={\widehat{X}^{(j)*}}.
\end{equation}
For $\mathcal X\in\mathbb R^{n\times p\times q}$, consider the
horizontal-slice penalty
\begin{equation}\label{eq:tensor-regularizer}
  g(\mathcal X)=\mu\sum_{i=1}^n\|\mathcal X(i,:,:)\|_F,
  \qquad \mu>0,\quad \ell_g=\mu\sqrt n .
\end{equation}
and the t-product Stiefel manifold
\begin{equation}\label{eq:tensor-stiefel}
  \operatorname{St}_t(n,p,q)=
  \{\mathcal X\in\mathbb R^{n\times p\times q}:
       \mathcal X^\top *\mathcal X=\mathcal I\},\qquad n\ge p .
\end{equation}
The identity tensor $\mathcal I$ has first frontal slice $I_p$ and all
others zero. By \eqref{eq:radmm-fourier}, the constraint gives
${\widehat{X}^{(j)*}} {\widehat{X}^{(j)}}=I_p$ for each $j$. Parseval's identity then yields
$\|\mathcal X\|_F^2=q^{-1}\sum_j\|{\widehat{X}^{(j)}}\|_F^2=p$.
The constraint is closed, so the manifold is compact.

\begin{proposition}\label{prop:tensor}
On $\operatorname{St}_t(n,p,q)$, the horizontal-slice penalty
\eqref{eq:tensor-regularizer} satisfies \cref{ass:normal} with
$(L_N,\kappa_N)=(2\mu\sqrt{nq},\sqrt q)$.
\end{proposition}
\begin{proof}
Every tensor in the normal space has the form $\mathcal Z=\mathcal X*\mathcal S$ with
$\mathcal S^\top=\mathcal S$~\cite{MWY25}. Since $\widehat{Z}^{(j)}=\widehat{X}^{(j)} \widehat{S}^{(j)}$, Parseval's
identity gives $q\|\mathcal Z\|_F^2=\sum_j\|S_j\|_F^2$.
Applying Parseval to row $i$ gives
\[
 \|\mathcal Z(i,:,:)\|_F^2
 =q^{-1}\sum_j\|(X_j)_{i:}S_j\|_2^2
 \le \max_j\|S_j\|_{\rm op}^2\,\|\mathcal X(i,:,:)\|_F^2 .
\]
Since $\max_j\|S_j\|_{\rm op}^2\le q\|\mathcal Z\|_F^2$,
\eqref{eq:normal-groups} holds with $\kappa=\sqrt q$.
The result follows from Proposition~\ref{prop:groups}.
\end{proof}

\begin{remark}\label{tensor_retr}
The globally defined t-polar retraction~\cite[Theorem~11]{MWY25}  $R_{\cX}(\cV)=(\cX+\cV)*(\cI+\cV^\top*\cV)^{-1/2}$ is the matrix
polar retraction on each Fourier slice. Remark~\ref{rem:radmm-polar}
and Parseval give $\|R_{\mathcal X}(\mathcal V)-\mathcal X\|_F^2
\le q^{-1}\sum_j\|V_j\|_F^2=\|\mathcal V\|_F^2$, verifying
\cref{ass:displacement} with $M_1=1$.  When $n=p$, each $X_j$ is unitary, so Parseval gives
$\|\mathcal X(i,:,:)\|_F^2=q^{-1}\sum_j\|(X_j)_{i:}\|_2^2=1$.
Thus a nonconstant horizontal-slice penalty requires $n>p$.
    
\end{remark}

\subsection{Product manifolds}\label{sec:radmm-products}
The following result allows any combination of matrix Stiefel, oblique,
and t-product Stiefel factors with their respective regularizers.
\begin{proposition}[Separable regularizers]\label{prop:product}
Let $\mathcal M=\prod_j\mathcal M_j\subset\bigoplus_j E_j$ have the standard
product metric, and let $g(x)=\sum_j g_j(x_j)$. If each $g_j$ is convex
and globally $\ell_{g,j}$-Lipschitz and each pair $(\mathcal M_j,g_j)$
satisfies \cref{ass:normal} with $(L_{N,j},\kappa_{N,j})$, then $g$ is globally
$(\sum_j\ell_{g,j}^2)^{1/2}$-Lipschitz and the product pair satisfies
\cref{ass:normal} with $L_N=\max_j L_{N,j}$ and $\kappa_N=\max_j\kappa_{N,j}$.
\end{proposition}
\begin{proof}
Cauchy--Schwarz gives the Lipschitz bound. Since $Q_x$ and $\partial g$
act componentwise, take the Euclidean norm of the factor estimates and
apply the triangle inequality together with
$\sum_j\|x_j-y_j\|^2\|s_j-t_j\|^2\le\|x-y\|^2\|s-t\|^2$.
\end{proof}

Groups may also span factors. If the blocks of factor $j$ satisfy
\eqref{eq:normal-groups} with $\kappa_j$, then
$\|w_{j,a}\|\le(\max_j\kappa_j)\|x_{j,a}\|\,\|w\|$. Summing the squared
bounds over any union of blocks preserves the criterion. For example,
merging corresponding rows across $q$ Stiefel factors yields
\begin{equation}\label{eq:coupled-group}
  g(x)=\mu\sum_{i=1}^n\Bigl(\sum_{j=1}^q\|x^{(j)}_{i:}\|_2^2\Bigr)^{1/2},
  \qquad (L_N,\kappa_N)=(2\mu\sqrt n,1).
\end{equation}
Stacking the $q$ matrices as frontal slices gives exactly the horizontal-slice
penalty \eqref{eq:tensor-regularizer} on $\operatorname{St}(n,p)^q$.
Here $n=p$ fixes each row norm at one, making the penalty constant.

A finite product of compact factors is compact. For a product retraction,
summing the squared factor displacement bounds gives \eqref{eq:retraction-lip} with
$M_1=\max_j M_{1,j}$, hence $M_1=1$ for the retractions above.

\section{Numerical Experiments}\label{sec:experiments}
In this section, we evaluate the computational performance of RADMM-F and RADMM-AdaF and compare them with state-of-the-art algorithms on three problems: sparse variable PCA, sparse oblique-manifold nonnegative matrix factorization, and slice-sparse tensor PCA.  The common experimental settings are described in
\cref{sec:experimental-settings}, followed by the three applications in
\cref{sec:spca,sec:somnmf,sec:tensor-pca}.
 All experiments are performed in MATLAB R2025b on a standard PC with a 2.8 GHz Intel Core i7 CPU.

\subsection{Parameter settings and evaluation protocol}
\label{sec:experimental-settings}
 We compare the proposed methods with ManPG~\cite{CMSZ20},
the Moreau-smoothed RADMM~\cite{LMS25}, ARADMM~\cite{DJHW26}, and
PenCPG-BB~\cite{XLY21}, as specified for each application below.

\paragraph{Algorithmic parameters}
Throughout this section, $\ell\geq1$ denotes a problem-dependent upper bound
on the Lipschitz constant of $\nabla f$ on the convex hull of the feasible
manifold.
The following parameter rules are used whenever the corresponding method
is included in an experiment. 
All methods use the same initial point $x^0\in\mathcal M$,
with all auxiliary primal variables and multipliers initialized to zero.

\begin{itemize}
    \item \textbf{RADMM-F and RADMM-AdaF.}
    We choose $\rho=\max\{2\ell,1000\}$ for RADMM-F and
    $\rho_{\mathrm{init}}=100$, $\tau=1.1$ for RADMM-AdaF.
    The adaptive implementation tests \eqref{eq:adaptive-descent}
    after two accepted updates in each fixed-penalty stage,
    with $c_1=1/2$.

    \item \textbf{RADMM.}
    We set $\rho=\max\{2\ell,1000\}$, the Moreau smoothing
    parameter $\gamma=10^{-8}$, and the constant
    stepsize $\eta=1/(\ell+\rho)$.

    \item \textbf{ARADMM.} The original paper~\cite{DJHW26} does not prescribe a unified practical
parameter-selection rule for the applications considered here.
We therefore adopt the following empirical settings
for all three test problems:
$\rho_0=\ell/4$, $\tau_0=1/\ell$, $\gamma_0=c_\gamma=10^{-4}/\|x^0\|.$
For $k\geq0$, we set
$\rho_k=\rho_0(1+k/100)^{1/3}$ and
$\tau_k=\tau_0(1+k/100)^{-1/3}.$
    \item \textbf{ManPG.}
    We use the parameter settings specified in~\cite{CMSZ20}.

    \item \textbf{PenCPG-BB.}
    We follow~\cite[Algorithm~1]{XLY21}, using the BB stepsize
    and the default penalty and radius specified
    in~\cite[Section~4.1]{XLY21}.
\end{itemize}

\paragraph{Stopping criteria}
For each problem, we use a common proximal KKT residual across all methods.
With $h=1/\ell$, define
\begin{equation}\label{eq:experimental-kkt}
\begin{aligned}
    S(x)
    &=\frac1h\norm{x-\prox_{hg}
      \bigl(x-h[\nabla f(x)-\nu(x)]\bigr)}_{\F},\\
    \KKT(x)&=\max\{S(x),r(x)\},
\end{aligned}
\end{equation}
where $\nu(x)$ denotes a normal multiplier term and $r(x)$ measures
constraint violation. Both will be specified below so that
$\KKT(x)=0$ if and only if $x$ is a feasible first-order stationary point.
Each method terminates when
\begin{equation}\label{eq:experimental-stopping}
    S(\widehat x_k)\leq10^{-4},\qquad
    r(\widehat x_k)\leq10^{-10},
\end{equation}
or after $50{,}000$ outer iterations.
The evaluation point $\widehat x_k$ is the current feasible iterate,
except for PenCPG-BB, whose evaluation point is specified in
\cref{sec:spca}.

\paragraph{Reported quantities}
All objective values refer to the original composite objective $F=f+g$,
including those reported for the Moreau-smoothed RADMM.
CPU denotes computation time in seconds, and KKT denotes the residual
in~\eqref{eq:experimental-kkt}. Each objective-gap plot uses
   $ F^\star=\min_{x\in\mathcal C}F(x),$
where $\mathcal C$ contains all recorded feasible iterates of the methods
included in that panel. Thus, $F^\star$ is an empirical reference, not a
certified global minimum.

\subsection{Sparse variable PCA}\label{sec:spca}
We consider the sparse variable PCA problem in~\cite{XLY21}:
\begin{equation}\label{eq:spca}
    \min_{X\in\St(n,p)}\quad
    F(X):=-\frac12\tr(X^\top MX)+\mu\norm{X}_{2,1},
\end{equation}
where the $\ell_{2,1}$ penalty promotes row sparsity.

\paragraph{Test instances.}
We generate $L\in\R^{n\times m}$ with independent standard normal entries
and set $M=LL^\top$, with $m=100$. We use
\[
\begin{gathered}
    (n,p)\in\{(500,5),(500,10),(1000,5),(1000,10)\},\\
    \mu=b\sqrt{p+\log n},\qquad b\in\{0.1,0.5,1\}.
\end{gathered}
\]
Each of the twelve configurations is repeated 10 times with independently
generated data and initial points. We generate $Q\in\R^{n\times p}$ with independent standard normal
entries and initialize $X_0=\polar(Q)$, where
$\polar(Q)=UV^\top$ for a thin singular value decomposition $Q=U\Sigma V^\top$.
All six algorithms are included in this experiment.

\paragraph{Problem-specific implementation}
The smooth gradient and its Lipschitz bound are
\[
    \nabla f(X)=-MX,\qquad \ell=\max\{1,\norm{L}_2^2\}.
\]
The manifold methods use the tangent projection $ \Proj_{\T_X\St(n,p)}(H)=H-X\sym(X^\top H)$ and polar retraction in~\cref{rem:radmm-polar}.
For $g(X)=\mu\norm{X}_{2,1}$, the proximal mapping $\prox_{hg}$ is
row-wise soft thresholding with threshold $h\mu$.
Following~\cite[Lemma~2.5]{XLY21}, define
\[
    B(X)=\sym\bigl(X^\top\nabla f(X)\bigr)
    +\mu\sum_{i:\norm{X_{i,:}}_2>0}
    \frac{X_{i,:}^\top X_{i,:}}{\norm{X_{i,:}}_2}.
\]
The quantities in~\eqref{eq:experimental-kkt} are
    $\nu(X)=XB(X) $ and $ r(X)=\norm{X^\top X-I_p}_{\F}.$
For PenCPG-BB, we use the polar factor of its current iterate
as the evaluation point $\widehat X_k$ for stopping and reporting.

\begin{figure}[t]
  \centering
  \includegraphics[width=\linewidth]{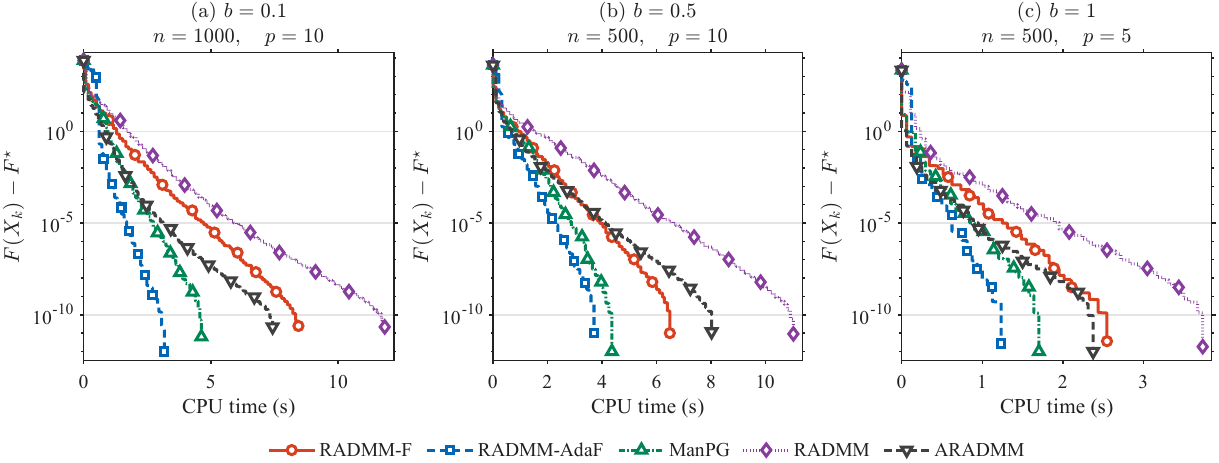}
  \caption{Objective gap versus CPU time for sparse variable PCA.}
  \label{fig:pca}
\end{figure}

\paragraph{Results}
\Cref{tab:pca} reports the arithmetic means of the terminal
objective $F(\widehat X)$ (Obj), CPU time in seconds (CPU),
and $\KKT(\widehat X)$ (KKT) over 10 repetitions.
At the reported precision, all six methods attain the same
mean objective values, with mean KKT residuals below $10^{-4}$
in every tested configuration.
\Cref{fig:pca} shows that RADMM-AdaF achieves the lowest mean CPU time in 10 of the
12 configurations, including all cases with $b=0.5$ and $b=1$.
PenCPG-BB is the fastest in the remaining two configurations,
namely $b=0.1$ with $(n,p)=(1000,5)$ and $(1000,10)$,
but its CPU cost increases substantially as $b$ grows.
RADMM-AdaF consistently requires less CPU time than
RADMM-F, ManPG, RADMM, and ARADMM.
RADMM-F is faster than RADMM in every configuration,
although it remains slower than ManPG.
ARADMM also requires more CPU time than ManPG
in all tested configurations.

The convergence plots in \cref{fig:pca} compare RADMM-F, RADMM-AdaF, ManPG, RADMM, and ARADMM in terms of the full objective gap $F(X_k)-F^\star$ versus CPU time. PenCPG-BB is included in the table but omitted from these plots because its raw iterates are generally infeasible.  \Cref{fig:pca} shows that RADMM-AdaF reduces the objective gap
rapidly in all three examples. It terminates with less CPU time
than RADMM-F, ManPG, RADMM, and ARADMM in these runs.
RADMM-F also requires less CPU time than RADMM in all three
examples, whereas ManPG is consistently faster than RADMM-F.
ARADMM requires less CPU time than RADMM in all three examples
and is faster than RADMM-F in panels~(a) and~(c), but slower
in panel~(b). These results illustrate the advantage
of RADMM-AdaF in reducing computational time across the tested dimensions and
regularization weights.

\begin{table}[H]
\caption{Sparse variable PCA: mean objective value (Obj), CPU time in seconds (CPU), and common KKT residual (KKT) over 10 repetitions. Here $m=100$ and $\mu=b\sqrt{p+\log n}$. The subscript $-k$ denotes multiplication by $10^{-k}$. Bold entries indicate the lowest CPU time among all six methods for each configuration.}
\label{tab:pca}
\centering\scriptsize\setlength{\tabcolsep}{2.3pt}
\textbf{Panel A: ManPG, RADMM, and ARADMM}\par\smallskip
\resizebox{\linewidth}{!}{\begin{tabular}{ccrrrrrrrrr}\toprule
$b$&$(n,p)$&\multicolumn{3}{c}{ManPG}&\multicolumn{3}{c}{RADMM}&\multicolumn{3}{c}{ARADMM}\\
&&Obj&CPU&KKT&Obj&CPU&KKT&Obj&CPU&KKT\\\midrule
0.1&(500,5)&-2427.6&2.1000&$9.92_{-5}$&-2427.6&4.1734&$9.97_{-5}$&-2427.6&2.6672&$9.95_{-5}$\\
&(500,10)&-4602.9&5.4656&$9.95_{-5}$&-4602.9&13.2313&$9.97_{-5}$&-4602.9&11.7781&$9.98_{-5}$\\
&(1000,5)&-4071.2&7.1625&$9.89_{-5}$&-4071.2&17.0328&$9.99_{-5}$&-4071.2&15.3547&$9.98_{-5}$\\
&(1000,10)&-7852.3&13.1859&$9.96_{-5}$&-7852.3&34.9766&$9.99_{-5}$&-7852.3&35.1469&$9.99_{-5}$\\
\addlinespace[2pt]
0.5&(500,5)&-2363.9&1.7578&$9.91_{-5}$&-2363.9&3.7781&$9.98_{-5}$&-2363.9&2.7500&$9.97_{-5}$\\
&(500,10)&-4491.8&5.5594&$9.93_{-5}$&-4491.8&13.0188&$9.98_{-5}$&-4491.8&11.4719&$9.98_{-5}$\\
&(1000,5)&-3978.4&6.7563&$9.90_{-5}$&-3978.4&16.4031&$9.98_{-5}$&-3978.4&14.6625&$9.96_{-5}$\\
&(1000,10)&-7691.9&13.7094&$9.96_{-5}$&-7691.9&36.2688&$9.99_{-5}$&-7691.9&34.7297&$9.98_{-5}$\\
\addlinespace[2pt]
1&(500,5)&-2284.6&2.2438&$9.90_{-5}$&-2284.6&4.3781&$9.98_{-5}$&-2284.6&3.0219&$9.96_{-5}$\\
&(500,10)&-4353.2&6.2609&$9.94_{-5}$&-4353.2&14.1781&$9.98_{-5}$&-4353.2&13.2734&$9.97_{-5}$\\
&(1000,5)&-3862.7&6.7344&$9.89_{-5}$&-3862.7&16.2516&$9.97_{-5}$&-3862.7&13.8563&$9.96_{-5}$\\
&(1000,10)&-7491.5&14.0281&$9.96_{-5}$&-7491.5&35.3906&$9.99_{-5}$&-7491.5&35.6266&$9.98_{-5}$\\
\bottomrule
\end{tabular}}
\par\bigskip
\textbf{Panel B: PenCPG-BB and the two proposed methods}\par\smallskip
\resizebox{\linewidth}{!}{\begin{tabular}{ccrrrrrrrrr}\toprule
$b$&$(n,p)$&\multicolumn{3}{c}{PenCPG-BB}&\multicolumn{3}{c}{RADMM-F (ours)}&\multicolumn{3}{c}{RADMM-AdaF (ours)}\\
&&Obj&CPU&KKT&Obj&CPU&KKT&Obj&CPU&KKT\\\midrule
0.1&(500,5)&-2427.6&1.9875&$8.80_{-5}$&-2427.6&2.7063&$9.94_{-5}$&-2427.6&\textbf{1.5797}&$9.86_{-5}$\\
&(500,10)&-4602.9&4.8922&$8.13_{-5}$&-4602.9&8.1391&$9.97_{-5}$&-4602.9&\textbf{3.8797}&$9.90_{-5}$\\
&(1000,5)&-4071.2&\textbf{4.8234}&$9.09_{-5}$&-4071.2&10.5938&$9.96_{-5}$&-4071.2&5.5078&$9.88_{-5}$\\
&(1000,10)&-7852.3&\textbf{8.3109}&$8.62_{-5}$&-7852.3&22.3000&$9.98_{-5}$&-7852.3&10.8500&$9.94_{-5}$\\
\addlinespace[2pt]
0.5&(500,5)&-2363.9&7.0672&$9.21_{-5}$&-2363.9&2.4250&$9.94_{-5}$&-2363.9&\textbf{1.1969}&$9.90_{-5}$\\
&(500,10)&-4491.8&28.4813&$9.57_{-5}$&-4491.8&8.3000&$9.96_{-5}$&-4491.8&\textbf{4.3984}&$9.94_{-5}$\\
&(1000,5)&-3978.4&29.0594&$9.37_{-5}$&-3978.4&10.1938&$9.97_{-5}$&-3978.4&\textbf{5.7000}&$9.89_{-5}$\\
&(1000,10)&-7691.9&67.6000&$9.95_{-5}$&-7691.9&22.1516&$9.97_{-5}$&-7691.9&\textbf{10.8266}&$9.95_{-5}$\\
\addlinespace[2pt]
1&(500,5)&-2284.6&19.0031&$9.79_{-5}$&-2284.6&2.9172&$9.95_{-5}$&-2284.6&\textbf{1.4625}&$9.88_{-5}$\\
&(500,10)&-4353.2&57.3594&$9.99_{-5}$&-4353.2&8.6297&$9.97_{-5}$&-4353.2&\textbf{4.7281}&$9.92_{-5}$\\
&(1000,5)&-3862.7&52.4922&$9.76_{-5}$&-3862.7&9.9984&$9.98_{-5}$&-3862.7&\textbf{5.6500}&$9.94_{-5}$\\
&(1000,10)&-7491.5&134.8797&$9.99_{-5}$&-7491.5&21.9609&$9.98_{-5}$&-7491.5&\textbf{11.9859}&$9.95_{-5}$\\
\bottomrule
\end{tabular}}
\end{table}

\subsection{Sparse oblique-manifold nonnegative matrix factorization}
\label{sec:somnmf}
We next consider the sparse oblique-manifold nonnegative matrix
factorization (SOMNMF) problem in~\cite{GMY21}
and~\cite[Section~5.3]{WBL25}:
\begin{equation}\label{eq:somnmf}
    \min_{X\in\Ob(n,p)}\quad
    F(X):=\frac14\sum_{i=1}^d\norm{P_i-Q_i(X\odot X)}_{\F}^2
    +\theta\norm{X}_1,
\end{equation}
where $P_i\in\R^{m_i\times p}$, $Q_i\in\R^{m_i\times n}$, and $\odot$
denotes the Hadamard product. The $\ell_1$ penalty promotes elementwise sparsity.

\paragraph{Test instance}
The dimensions and regularization weight are
\[
    d=10,\qquad m_i=100,\qquad n=10,\qquad p=100,\qquad\theta=0.1.
\]
In our implementation, all entries of $P_i$ and $Q_i$ are drawn
independently from the standard normal distribution. We initialize
   $ (X_0)_{:,j}=\frac{(A_0)_{:,j}}{\norm{(A_0)_{:,j}}_2}
    $, $ j=1,\ldots,p,$
where we generate $A_0\in\R^{n\times p}$ with independent standard normal entries.
We compare ManPG, RADMM, ARADMM, RADMM-F, and RADMM-AdaF.

\paragraph{Problem-specific implementation}
Let $H=\sum_{i=1}^dQ_i^\top Q_i$ and $C=\sum_{i=1}^dQ_i^\top P_i$.
Then
\begin{equation}\label{eq:somnmf-gradient}
\begin{aligned}
    \nabla f(X)=X\odot\bigl(H(X\odot X)-C\bigr),\quad
    \ell=\max\left\{1,3\norm{H}_2+\max_{j,k}\abs{C_{jk}}\right\}.
\end{aligned}
\end{equation}
We use the tangent projection
    $[\Proj_{\T_X\Ob(n,p)}(G)]_{:,j}
    =G_{:,j}-X_{:,j}(X_{:,j}^\top G_{:,j})$
and the retraction in~\cref{rem:oblique-retraction}.
For $g(X)=\theta\norm{X}_1$, $\prox_{hg}$ is entrywise soft thresholding
with threshold $h\theta$.
Let $B(X)$ be the diagonal matrix with entries
\[B_{jj}(X)=X_{:,j}^\top[\nabla f(X)]_{:,j}+\theta\norm{X_{:,j}}_1,\qquad j=1,\ldots,p.\]
The quantities in~\eqref{eq:experimental-kkt} are
    $\nu(X)=XB(X)$ and $
    r(X)=\norm{\operatorname{diag}(X^\top X)-\bm1_p}_F.$

\begin{figure}[t]
  \centering\includegraphics[width=\linewidth]
  {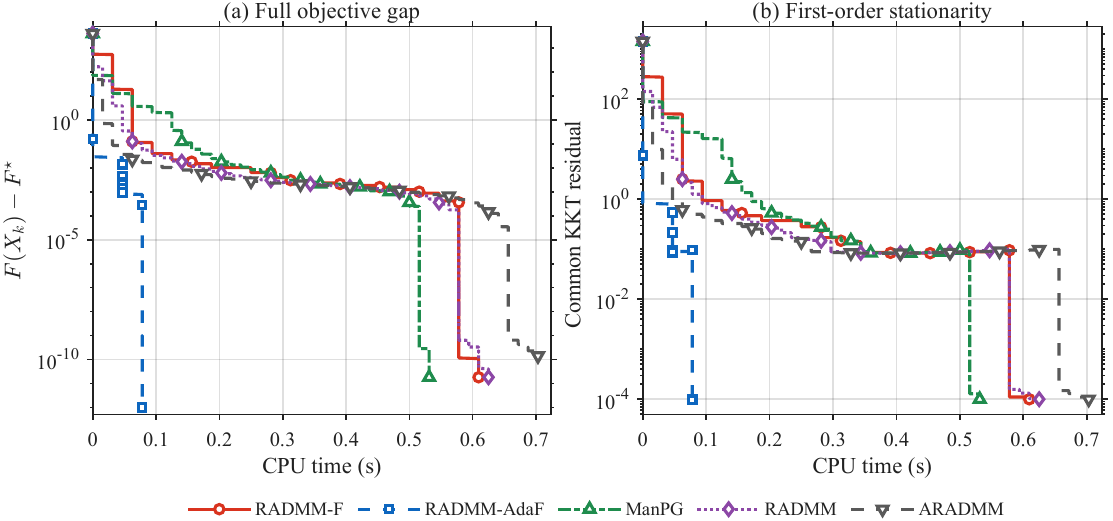}
  \caption{Convergence comparison on the SOMNMF problem: (a) full objective gap and (b) common KKT residual versus CPU time. }
  \label{fig:somnmf}
\end{figure}

\paragraph{Results}
\Cref{fig:somnmf} shows the objective gap and common KKT residual
versus CPU time. RADMM-AdaF reduces both quantities rapidly
and reaches the prescribed  tolerance with the least
CPU time. ManPG is faster than RADMM-F and RADMM, which exhibit
comparable computational performance. ARADMM also reaches the
prescribed tolerance but requires the most CPU time among
the five methods.  This experiment demonstrates the
efficiency of RADMM-AdaF, with an advantage in both objective reduction and
the time required to attain the prescribed accuracy.

\subsection{Slice-sparse tensor PCA on NATOPS}\label{sec:tensor-pca}
We consider a real-data slice-sparse tensor PCA problem using the NATOPS
dataset from the UEA archive~\cite{BDL18}. The dataset contains 180 training
and 180 test sequences from six gesture classes. Each sequence has 51 time
points and 24 coordinate channels, corresponding to the three-dimensional
coordinates of eight locations on the hands and arms.

\paragraph{Data preparation}
We use the official training split to construct
$\mathcal D\in\R^{n\times m\times q}$, with $n=24$, $m=180$, and $q=51$.
The entry $\mathcal D_{ist}$ represents channel $i$ of sequence $s$ at
time point $t$. We center each channel at each time point across the
training sequences and scale it by its pooled root-mean-square deviation:
\begin{equation}\label{eq:preprocessing}
\begin{aligned}
    \bar D_{it}&=\frac1m\sum_{s=1}^m\mathcal D_{ist},\\
    \sigma_i&=\left[\frac1{mq}\sum_{s=1}^m\sum_{t=1}^q
    (\mathcal D_{ist}-\bar D_{it})^2\right]^{1/2},\\
    \cA_{ist}&=\frac{\mathcal D_{ist}-\bar D_{it}}
    {\sqrt{mq}\,\max\{\sigma_i,10^{-12}\}}.
\end{aligned}
\end{equation}
All preprocessing statistics are computed from the training split, and
$\norm{\cA(i,:,:)}_{\F}\leq1$ for every channel. We retain all 51 time
points and the original channel ordering.

\paragraph{Optimization model}
We solve
\begin{equation}\label{eq:tensor-pca}
    \min_{\cX\in\St_t(n,p,q)}\quad
    F(\cX):=-\frac12\norm{\cA^\top*\cX}_{\F}^2
    +\mu\sum_{i=1}^n\norm{\cX(i,:,:)}_{\F},
\end{equation}
where $\St_t(n,p,q)$ is the tensor Stiefel manifold defined
in~\eqref{eq:tensor-stiefel}. The regularizer promotes sparsity
of entire horizontal slices, selecting coordinate channels jointly across
components and temporal indices. We set $p=5$ and
$\mu=0.1\sqrt{p+\log n}$.

\paragraph{Problem-specific implementation}
We compare RADMM-F, RADMM-AdaF, RADMM, and ARADMM, initialized at
$\cX_0=\polar_t(\cG_0)$, where $\cG_0\in\R^{n\times p\times q}$ has
independent standard normal entries. We use the tensor Stiefel geometry
in~\cite{MWY25} and the t-polar retraction in~\cref{tensor_retr}. The gradient and Lipschitz bound are
\begin{equation}\label{eq:tensor-gradient}
\begin{aligned}
    \nabla f(\cX)=-\cA*(\cA^\top*\cX),\quad
    \ell=\max\left\{1,
    \max_{1\leq j\leq q}\norm{\widehat A^{(j)}}_2^2\right\}.
\end{aligned}
\end{equation} 
The proximal mapping of $g$ is computed by horizontal-slice soft
thresholding in the original tensor domain:
\[
    [\prox_{hg}(\cZ)](i,:,:)=
    \begin{cases}
    \left(1-\dfrac{h\mu}{\norm{\cZ(i,:,:)}_{\F}}\right)\cZ(i,:,:),
        &\norm{\cZ(i,:,:)}_{\F}>h\mu,\\
    0,&\norm{\cZ(i,:,:)}_{\F}\leq h\mu.
    \end{cases}
\]
To specify the KKT residual, define
\[
    \cU(\cX)(i,:,:)=
    \begin{cases}
    \dfrac{\cX(i,:,:)}{\norm{\cX(i,:,:)}_{\F}},
        &\norm{\cX(i,:,:)}_{\F}>0,\\
    0,&\norm{\cX(i,:,:)}_{\F}=0,
    \end{cases}
\]
and
   $ \cB(\cX)=\sym_t\bigl(\cX^\top*
    [\nabla f(\cX)+\mu\cU(\cX)]\bigr)$, where
    $\sym_t(\cC)=\frac12(\cC+\cC^\top)$.
The quantities in~\eqref{eq:experimental-kkt} are 
    $\nu(\cX)=\cX*\cB(\cX)$ and
    $r(\cX)=\norm{\cX^\top*\cX-\cI}_{\F}.$
The product $\cX^\top*\cS$ is independent of the choice of
$\cS\in\partial g(\cX)$, since subgradients differ only on zero horizontal
slices. Thus, at a feasible stationary point, the t-symmetric multiplier
is precisely $\cB(\cX)$.

\begin{figure}[t]
  \centering
  \includegraphics[width=\linewidth]{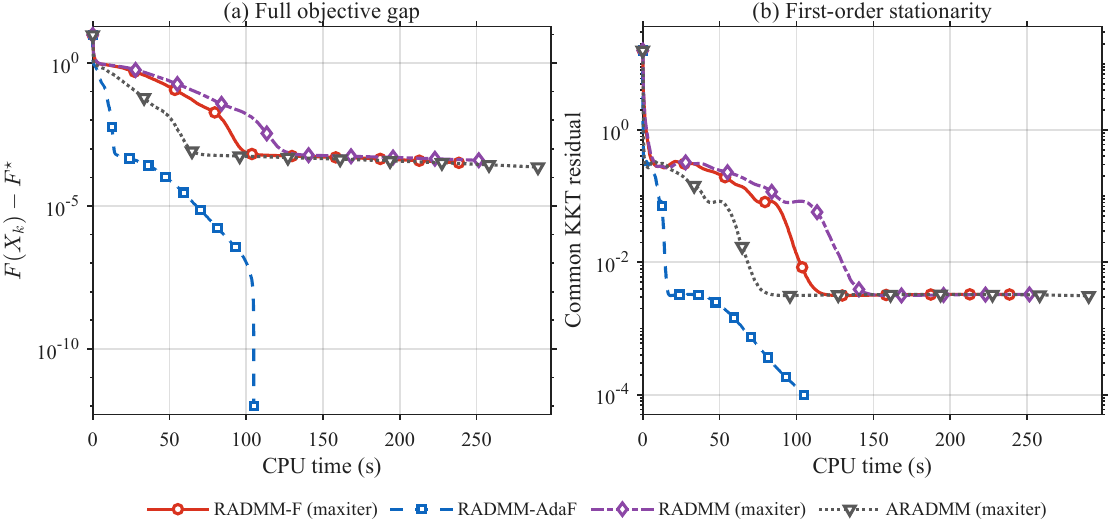}
  \caption{Convergence comparison for slice-sparse tensor PCA on NATOPS: (a) full objective gap and (b) common KKT residual versus CPU time.}\label{fig:tensor}
\end{figure}

\paragraph{Results}
\Cref{fig:tensor} shows the objective gap and common KKT residual
versus CPU time.  RADMM-AdaF reduces
both quantities rapidly and is the only method to meet the
stopping criterion within the iteration limit. RADMM-F makes
faster progress than RADMM during the intermediate stage.
ARADMM reduces both quantities earlier than RADMM-F and RADMM.
However, all three methods reach the iteration limit with
KKT residuals remaining above the prescribed tolerance. This example highlights the advantage of RADMM-AdaF on problems
where competing methods attain small objective gaps but struggle
to achieve the required accuracy.

\section{Conclusion}\label{sec:conclusion}
We have developed a single-loop Riemannian ADMM ~\cref{alg:fixed} (RADMM-F) and its adaptive variant ~\cref{alg:adaptive} (RADMM-AdaF) with a fixed penalty parameter for composite optimization with nonsmooth regularizer over compact embedded manifolds. Based on a novel normal compatibility condition  proposed in~\eqref{eq:normal}, 
the presented algorithms obtain an $O(\varepsilon^{-2})$ iteration complexity. 
% To the best of our knowledge, this is the first such complexity
% bound for a single-loop Riemannian ADMM. 
The $O(\varepsilon^{-2})$ convergence is applicable for several important group norm regularizers on Stiefel, oblique, product, and tensor manifolds. Numerical experiments on sparse PCA, sparse oblique-manifold
nonnegative matrix factorization, and slice-sparse tensor PCA
demonstrate the practical effectiveness of the proposed methods,
particularly the computational efficiency of RADMM-AdaF.

\bibliographystyle{alpha}
\bibliography{radmm}

@inproceedings{AG06,
  author        = {Pierre-Antoine Absil and Kyle A. Gallivan},
  title         = {Joint diagonalization on the oblique manifold for independent component analysis},
  booktitle     = {Proceedings of the 2006 IEEE International Conference on Acoustics, Speech and Signal Processing},
  volume        = {5},
  pages         = {V945--V948},
  publisher     = {IEEE},
  year          = {2006}
}

@book{AMS08,
  author        = {Pierre-Antoine Absil and R. Mahony and R. Sepulchre},
  title         = {Optimization Algorithms on Matrix Manifolds},
  publisher     = {Princeton University Press},
  address       = {Princeton, NJ},
  year          = {2008}
}

@article{BAC19,
  author        = {Nicolas Boumal and Pierre-Antoine Absil and Coralia Cartis},
  title         = {Global rates of convergence for nonconvex optimization on manifolds},
  journal       = {IMA Journal of Numerical Analysis},
  volume        = {39},
  number        = {1},
  pages         = {1--33},
  year          = {2019}
}

@misc{BDL18,
  author        = {Anthony Bagnall and Hoang Anh Dau and Jason Lines and Michael Flynn and James Large and Aaron Bostrom and Paul Southam and Eamonn Keogh},
  title         = {The {UEA} multivariate time series classification archive, 2018},
  year          = {2018},
  archiveprefix = {arXiv},
  eprint        = {1811.00075}
}

@book{Bou23,
  author        = {Nicolas Boumal},
  title         = {An Introduction to Optimization on Smooth Manifolds},
  publisher     = {Cambridge University Press},
  year          = {2023}
}

@article{CMSZ20,
  author        = {Shixiang Chen and Shiqian Ma and Anthony Man-Cho So and Tong Zhang},
  title         = {Proximal gradient method for nonsmooth optimization over the {Stiefel} manifold},
  journal       = {SIAM Journal on Optimization},
  volume        = {30},
  pages         = {210--239},
  year          = {2020}
}

@article{CZC10,
  author        = {Xin Chen and Changliang Zou and R. Dennis Cook},
  title         = {Coordinate-independent sparse sufficient dimension reduction and variable selection},
  journal       = {The Annals of Statistics},
  volume        = {38},
  number        = {6},
  pages         = {3696--3723},
  year          = {2010}
}

@inproceedings{DJHW26,
  author        = {Kangkang Deng and Jiachen Jin and Jiang Hu and Hongxia Wang},
  title         = {Adaptive {Riemannian} {ADMM} for nonsmooth optimization: Optimal complexity without smoothing},
  booktitle     = {Advances in Neural Information Processing Systems},
  volume        = {38},
  year          = {2025}
}

@article{DP23,
  author        = {Kangkang Deng and Zheng Peng},
  title         = {A manifold inexact augmented {Lagrangian} method for nonsmooth optimization on {Riemannian} submanifolds in {Euclidean} space},
  journal       = {IMA Journal of Numerical Analysis},
  volume        = {43},
  number        = {3},
  pages         = {1653--1684},
  year          = {2023}
}

@misc{FJHY25,
  author        = {Shuailing Feng and Yuhang Jiang and Wen Huang and Shihui Ying},
  title         = {A {Riemannian} accelerated proximal gradient method},
  year          = {2025},
  archiveprefix = {arXiv},
  eprint        = {2509.21897}
}

@article{GMY21,
  author        = {Ziyang Guo and Anyou Min and Bing Yang and Junhong Chen and Hong Li and Junbin Gao},
  title         = {A sparse oblique-manifold nonnegative matrix factorization for hyperspectral unmixing},
  journal       = {IEEE Transactions on Geoscience and Remote Sensing},
  volume        = {60},
  pages         = {1--13},
  year          = {2022}
}

@misc{HS24,
  author        = {Wen Huang and Wutao Si},
  title         = {A {Riemannian} proximal {Newton}-{CG} method},
  year          = {2024},
  archiveprefix = {arXiv},
  eprint        = {2405.08365}
}

@article{HW22,
  author        = {Wen Huang and Ke Wei},
  title         = {{Riemannian} proximal gradient methods},
  journal       = {Mathematical Programming},
  volume        = {194},
  pages         = {371--413},
  year          = {2022}
}

@article{HW22a,
  author        = {Wen Huang and Ke Wei},
  title         = {An extension of fast iterative shrinkage-thresholding algorithm to {Riemannian} optimization for sparse principal component analysis},
  journal       = {Numerical Linear Algebra with Applications},
  volume        = {29},
  number        = {1},
  eid           = {e2409},
  year          = {2022}
}

@article{HW23,
  author        = {Wen Huang and Ke Wei},
  title         = {An inexact {Riemannian} proximal gradient method},
  journal       = {Computational Optimization and Applications},
  volume        = {85},
  number        = {1},
  pages         = {1--32},
  year          = {2023}
}

@inproceedings{KGB16,
  author        = {Artiom Kovnatsky and Klaus Glashoff and Michael M. Bronstein},
  title         = {{MADMM: A generic algorithm for non-smooth optimization on manifolds}},
  booktitle     = {Proceedings of the European Conference on Computer Vision},
  publisher     = {Springer},
  pages         = {680--696},
  year          = {2016}
}

@article{LCD21,
  author        = {Xiao Li and Shixiang Chen and Zengde Deng and Qing Qu and Zhihui Zhu and Anthony Man-Cho So},
  title         = {Weakly convex optimization over {Stiefel} manifold using {Riemannian} subgradient-type methods},
  journal       = {SIAM Journal on Optimization},
  volume        = {31},
  number        = {3},
  pages         = {1605--1634},
  year          = {2021}
}

@article{LMS25,
  author        = {Jiaxiang Li and Shiqian Ma and Tejes Srivastava},
  title         = {A {Riemannian} alternating direction method of multipliers},
  journal       = {Mathematics of Operations Research},
  volume        = {50},
  number        = {4},
  pages         = {3222--3242},
  year          = {2025}
}

@article{LO14,
  author        = {Rongjie Lai and Stanley Osher},
  title         = {A splitting method for orthogonality constrained problems},
  journal       = {Journal of Scientific Computing},
  volume        = {58},
  number        = {2},
  pages         = {431--449},
  year          = {2014}
}

@article{MWY25,
  author        = {Xian-Peng Mao and Ying Wang and Yu-Ning Yang},
  title         = {Computation over t-product based tensor {Stiefel} manifold: A preliminary study},
  journal       = {Journal of the Operations Research Society of China},
  volume        = {13},
  number        = {4},
  pages         = {1108--1156},
  year          = {2025}
}

@article{SAH24,
  author        = {Wutao Si and Pierre-Antoine Absil and Wen Huang and Rujun Jiang and Simon Vary},
  title         = {A {Riemannian} proximal {Newton} method},
  journal       = {SIAM Journal on Optimization},
  volume        = {34},
  number        = {1},
  pages         = {654--681},
  year          = {2024}
}

@inproceedings{TL12,
  author        = {Jiliang Tang and Huan Liu},
  title         = {Unsupervised feature selection for linked social media data},
  booktitle     = {Proceedings of the 18th ACM SIGKDD International Conference on Knowledge Discovery and Data Mining},
  publisher     = {ACM},
  pages         = {904--912},
  year          = {2012}
}

@article{WBL25,
  author        = {Lei Wang and Le Bao and Xin Liu},
  title         = {A decentralized proximal gradient tracking algorithm for composite optimization on {Riemannian} manifolds},
  journal       = {Journal of Machine Learning Research},
  volume        = {26},
  number        = {106},
  pages         = {1--37},
  year          = {2025}
}

@article{WY23,
  author        = {Qinsi Wang and Wei Hong Yang},
  title         = {Proximal quasi-{Newton} method for composite optimization over the {Stiefel} manifold},
  journal       = {Journal of Scientific Computing},
  volume        = {95},
  number        = {2},
  eid           = {39},
  year          = {2023}
}

@article{WY24,
  author        = {Qinsi Wang and Wei Hong Yang},
  title         = {An adaptive regularized proximal {Newton}-type methods for composite optimization over the {Stiefel} manifold},
  journal       = {Computational Optimization and Applications},
  volume        = {89},
  number        = {2},
  pages         = {419--457},
  year          = {2024}
}

@article{XLY21,
  author        = {Nachuan Xiao and Xin Liu and Ya-xiang Yuan},
  title         = {Exact penalty function for {$\ell_{2,1}$} norm minimization over the {Stiefel} manifold},
  journal       = {SIAM Journal on Optimization},
  volume        = {31},
  number        = {4},
  pages         = {3097--3126},
  year          = {2021}
}

@inproceedings{YSM11,
  author        = {Yi Yang and Heng Tao Shen and Zhigang Ma and Zi Huang and Xiaofang Zhou},
  title         = {{$\ell_{2,1}$}-norm regularized discriminative feature selection for unsupervised learning},
  booktitle     = {Proceedings of the Twenty-Second International Joint Conference on Artificial Intelligence},
  pages         = {1589--1593},
  year          = {2011}
}

@article{ZBDZ23,
  author        = {Yuhao Zhou and Chenglong Bao and Chao Ding and Jun Zhu},
  title         = {A semismooth {Newton} based augmented {Lagrangian} method for nonsmooth optimization on matrix manifolds},
  journal       = {Mathematical Programming},
  volume        = {201},
  number        = {1},
  pages         = {1--61},
  year          = {2023}
}

@article{ZMZ20,
  author        = {Junyu Zhang and Shiqian Ma and Shuzhong Zhang},
  title         = {Primal-dual optimization algorithms over {Riemannian} manifolds: An iteration complexity analysis},
  journal       = {Mathematical Programming},
  volume        = {184},
  number        = {1},
  pages         = {445--490},
  year          = {2020}
}

@inproceedings{DSH26,
  author        = {Zhanwang Deng and Yuqiu Su and Wen Huang},
  title         = {A proximal {ADMM} for multiblock problems with block anti-upper triangular constraints},
  booktitle     = {Proceedings of the 43rd International Conference on Machine Learning},
  series        = {Proceedings of Machine Learning Research},
  volume        = {306},
  pages         = {24284--24312},
  year          = {2026}
}

@article{JLMZ19,
  author        = {Bo Jiang and Tianyi Lin and Shiqian Ma and Shuzhong Zhang},
  title         = {Structured nonconvex and nonsmooth optimization: Algorithms and iteration complexity analysis},
  journal       = {Computational Optimization and Applications},
  volume        = {72},
  pages         = {115--157},
  year          = {2019}
}

@misc{Yuan24,
  author        = {Ganzhao Yuan},
  title         = {{ADMM} for nonsmooth composite optimization under orthogonality constraints},
  year          = {2024},
  archiveprefix = {arXiv},
  eprint        = {2405.15129},
  note          = {Revised 2025}
}

\end{document}